\documentclass{birkjour}
\usepackage{hyperref}
\usepackage{microtype}
\usepackage{amssymb, color, hyperref}
\usepackage{tikz-cd}
\usepackage{amscd}
\newtheorem{thm}{Theorem}[section]
\newtheorem{prop}[thm]{Proposition}
\newtheorem{cor}[thm]{Corollary}
\newtheorem{lem}[thm]{Lemma}
\theoremstyle{definition}
\newtheorem{defn}[thm]{Definition}
\theoremstyle{remark}
\newtheorem{rmk}[thm]{Remark}
\newtheorem{ex}[thm]{Example}
\numberwithin{equation}{section}
\newcommand{\htf}{H \times_{c,\alpha} G}
\newcommand{\NN}{\mathbb{N}}
\newcommand{\ZZ}{\mathbb{Z}}
\newcommand{\G}{\mathcal{G}}
\newcommand{\go}{G^{(0)}}

\usepackage[normalem]{ulem}

\allowdisplaybreaks

\title[A Principal Groupoid Model for Kirchberg Algebras]{A Principal Groupoid Model for Kirchberg Algebras}
\author{Dolapo Oyetunbi}
\address{Department of Mathematics and Statistics, University of Windsor, Ontario, Canada}
\email{doyetunb@uwindsor.ca}

\author{Dilian Yang}
\address{Department of Mathematics and Statistics, University of Windsor, Ontario, Canada}
\email{dyang@uwindsor.ca}
\date{\today}
\begin{document}
\begin{abstract}
In this paper, we investigate the structural properties of twisted products of groupoids $H$ and $G$, determined by a cocycle $c$ on $H$ and a groupoid automorphism $\alpha$ of $G$. As an application, we show that every Kirchberg algebra can be realized as the $C^*$-algebra of a principal, amenable groupoid arising as such a twisted product. Moreover, we show that the $p$-adic ring $C^*$-algebra admits a $C^*$-diagonal with finite-dimensional connected spectrum.
\end{abstract}

\maketitle

\section{Introduction}\label{sec:intro}
Simple, separable, nuclear, purely infinite $C^*$-algebras (i.e. Kirchberg algebras) form an important class within the classification program for \(C^*\)-algebras. The existence of Cartan subalgebras in \(C^*\)-algebras is closely connected to the Universal Coefficient Theorem (UCT) \cite{BL17}. The pure state extension property characterizes an important subclass of Cartan subalgebras called \(C^*\)-diagonals. In recent years, there has been growing research interest in the existence and properties of \(C^*\)-diagonals in classifiable simple \(C^*\)-algebras \cite{BCSA16, ES26b, ES26a, ES26,  NR26, Li+Raad23, Li+Renault19,  DO24, SW25}, as a step towards understanding the structure and classification of their Cartan subalgebras.

By the Kumjian–Renault theory, a \(C^*\)-algebra that admits a \(C^*\)-diagonal can be described by a groupoid model. To investigate the existence of \(C^*\)-diagonals in a broad class of purely infinite simple \(C^*\)-algebras, Brown et al. \cite{BCSA16} introduced the twisted product groupoids \(G_\alpha^\infty\). This construction allowed them to reduce the question of which classifiable algebras admit amenable principal groupoid models to the study of simple \(C^*\)-algebras arising from amenable principal groupoids \(G\) equipped with a suitable groupoid automorphism \(\alpha\). They showed that every Kirchberg algebra with the \(K\)-theory of a simple $AF$-algebra or certain simple $A\mathbb{T}$-algebra admits an amenable, principal, ample groupoid model.

Here, we investigate the general case of a twisted product groupoid $\htf$, where $G$ and $H$ are étale groupoids, $c\colon H\to\mathbb{Z}$ is a cocycle, and $\alpha\colon G\to G$ is a groupoid automorphism. We first study the structural properties of the associated $C^*$-algebra and establish sufficient conditions for it to be simple, nuclear, and purely infinite, as well as to admit a $C^*$-diagonal. As an application of these results, we prove that every Kirchberg algebra admits a principal groupoid model arising from a twisted product groupoid. More precisely, we obtain the following result.
\begin{thm}[see Corollary \ref{C:main}]
    Let $A$ be a UCT Kirchberg $C^*$-algebra. Then there exists an amenable, principal, minimal, second countable, locally compact Hausdorff, \' etale groupoid $\mathcal{G}$ with finite-dimensional unit space $\mathcal{G}^{(0)}$ such that
    \( A \cong C_r^*(\mathcal{G})\).
\end{thm}
We note that, independently of our work and using different methods, Evington and Sibbel have recently obtained a related result \cite{ES26a}. Their work appeared while the present manuscript was in the last stage of preparation.

Our approaches share several common ingredients but differ in their underlying constructions. In particular, both build on Katsura's topological graph realization of unital UCT Kirchberg algebras and make use of liberation techniques. Evington and Sibbel apply these techniques to a topological graph $E$ together with a minimal dynamical system $(X,\varphi)$. In contrast, our approach is based on twisted product groupoids $\htf$, constructed from two étale groupoids $G$ and $H$, a groupoid automorphism $\alpha\colon G\to G$, and a cocycle $c\colon H\to\mathbb{Z}$. We show that, under suitable assumptions, the Deaconu--Renault groupoid associated with their construction can be realized as a twisted product groupoid of the type considered here (see remark \ref{R:groupoid_comp}). Our framework, however, is not restricted to groupoids arising from minimal dynamical systems $(X,\varphi)$. Instead, it allows us to work with a broader class of principal groupoids admitting suitable automorphisms.

A key building block in the proof of our main result is the existence of a groupoid automorphism of a principal groupoids that induces a free action on its orbit space. Building on the earlier work of Evington and Sibbel \cite{ES26}, we establish the existence of such automorphisms for a broad class of principal groupoids.
\begin{thm}[see Theorem \ref{T:aut-existence}]
Let $X$ be a second-countable, locally compact Hausdorff space admitting a
minimal homeomorphism. Let $A$ be a UCT Kirchberg algebra such that
$K_*(A)\cong K_*(C_0(X))$. If $A$ is unital, assume that $X$ is compact
and that the isomorphism can be chosen to map $[1_A]$ to
$[1_{C(X)}]$.

Then there exist a principal, minimal, second-countable, locally compact
Hausdorff étale groupoid $\G$ and a groupoid automorphism
$\alpha\colon \G\to \G$ such that:
\begin{enumerate}
    \item[(i)] $A\cong C_r^*(\G)$;
    \item[(ii)] the induced action of $\mathbb{Z}$ from $\alpha$ on the orbit space $\G^{(0)}/\G$ is free.
\end{enumerate}
\end{thm}
We highlight several classes of Kirchberg algebras that admit $C^*$-diagonals distinct from those arising from the general constructions.
\begin{cor}[see Corollary \ref{C:graph-Kirch}]
    Let $E$ be a strongly connected finite directed graph with period 1. Then  the graph C*-algebra $\mathcal{O}(E)$ is a UCT Kirchberg algebra admitting a \(C^*\)-diagonal whose spectrum has covering dimension at most 3.
\end{cor}
\begin{cor}[see Corollary \ref{C:adic-diag}]
    Let $p\ge 2$ be a natural number. Then the $p$-adic ring $C^*$-algebra $\mathcal{Q}_p$ is a unital UCT Kirchberg algebra admitting a $C^*$-diagonal with finite-dimensional connected spectrum.
\end{cor}
We outline the needed background in Section \ref{sec:prelims}. In Section \ref{sec:twisted}, we introduce the construction of the twisted product groupoid associated with groupoids \(G\) and \(H\), a cocycle \(c\colon H\to\mathbb{Z}\), and an automorphism of \(G\). The cocycle \(c\) induces a cocycle on the twisted product groupoid. We begin by identifying the skew-product groupoid associated with this induced cocycle with the product of the skew-product groupoids associated with \(c\) and \(G\). This identification allows us to realize the full groupoid \(C^*\)-algebra of the twisted product groupoid as a corner of a crossed-product \(C^*\)-algebra as well as compute the $K$-theory of the $C^*$-algebra.

In Section \ref{sec:structure}, we establish sufficient conditions for the twisted product groupoid constructed in Section \ref{sec:twisted} to be minimal, principal, amenable, and locally contracting. These properties will play a key role in the construction of Kirchberg algebras in the next section. Section \ref{sec:kirch} focuses on realizing every Kirchberg algebra as the groupoid \(C^*\)-algebra of a principal twisted product groupoid. We first establish the existence of a principal étale groupoid \(G\) and a groupoid automorphism \(\alpha\) satisfying suitable conditions with \(C^*(G)\cong\mathcal{O}_\infty\). We then use the Deaconu--Renault groupoid associated with Katsura's topological graph for a unital UCT Kirchberg algebra to obtain the groupoid \(H\) and cocycle \(c\) needed to construct the twisted product groupoid \(\htf\). Finally, we apply our main construction to study graph $C^*$-algebras and $p$-adic ring $C^*$-algebras, and show that the latter admit a $C^*$-diagonal with finite-dimensional connected spectrum.

\vspace{1em}
\noindent \textbf{AI statement.} The authors used ChatGPT to assist with literature searches and improve the presentation of the manuscript. 

\medskip
\noindent\textbf{Acknowledgements.} This work is partially supported by an NSERC Discovery Grant.

\section{Preliminaries}\label{sec:prelims}
This section contains some necessary background for the remainder of the paper. We set $\mathbb{N}_0$ to be the set of natural numbers, including $0$. For a group $\Gamma$, we use $1_{\Gamma}$ to represent its identity.

\subsection{Groupoids and $C^*$-diagonals}
A groupoid is a small category $\G$ where every morphism is invertible, and a topological groupoid $\G$ is a groupoid equipped with a topology for which the inversion map and the composition map are continuous. We call such a groupoid \textit{\' etale} if its range map $r$ is a local homeomorphism. 

For a groupoid $\G$ and $u$ in the unit space $\G^{(0)}$, the orbit of $u$ is
\[
[u] = \{ r(g) : g \in \G,\ s(g)=u \}= \{ s(g) : g \in \G,\ r(g)=u \}.
\]
Notice that, for $u,v \in \G^{(0)}$, 
\(
[u] = [v]
\)
if and only if there exists $g \in \G$ such that \(
s(g)=u \) and  \(r(g)=v\). Moreover, for any $g \in \G$, we have
\(
[s(g)] = [r(g)]\). We define the isotropy subgroup at $u\in \G^{(0)}$ as $\G_{u}^u =\{ g\in \G : r(g)= s(g)=u\}$ and the isotropy group $\operatorname{Iso}(\G)= \{ g\in \G : r(g)= s(g)\}$. 

A topological groupoid $\G$ is \textit{minimal} if $[u]$ is dense in $\G^{(0)}$ for every $u\in \G^{(0)}$, \textit{topologically principal} if $\{ u\in \G^{(0)}: \G_u^u =\{u\}\}$ is dense in $\G^{(0)}$, and \textit{principal} if $\G_u^u =\{u\}$ for every $u\in \G^{(0)}$. 

Two groupoid $C^*$-algebras can be associated with a locally compact, Hausdorff, étale groupoid $\mathcal{G}$. The full groupoid $C^*$-algebra, denoted by $C^*(\mathcal{G})$, is the completion of the convolution $^*$-algebra $C_c(\mathcal{G})$ with respect to the universal $C^*$-norm \cite{SSW20}. In contrast, the reduced groupoid $C^*$-algebra, denoted by $C_r^*(\mathcal{G})$, is the completion of $C_c(\mathcal{G})$ with respect to the reduced norm, which is induced by the family of left regular representations $\{\lambda_u\}_{u\in\mathcal{G}^{(0)}}$. These two groupoid $C^*$-algebras coincide when $\G$ is amenable \cite{DR20}.

	\begin{defn}
		Let \(\mathcal{B}\) be a \(C^*\)-subalgebra of a \(C^*\)-algebra \(\mathcal{A}\). We say that \(\mathcal{B}\) is a Cartan subalgebra of \(\mathcal{A}\) if
		\begin{enumerate}
			\item[(1)] \(\mathcal{B}\) is a maximal abelian \(C^*\)-subalgebra of \(\mathcal{A}\);
			\item[(2)] \(\mathcal{B}\) is regular in \(\mathcal{A}\), that is, \(\mathcal{A}\) is generated by the set of normalizers
			\[
			N_{\mathcal{A}}(\mathcal{B}) = \{ n \in \mathcal{A} : n\mathcal{B} n^*, n^* \mathcal{B} n \subseteq \mathcal{B} \};
			\]
			\item[(3)] There exists a faithful conditional expectation \(\mathcal{E}: \mathcal{A} \rightarrow \mathcal{B}\).
		\end{enumerate}
	\end{defn}
	\begin{defn}\label{defn:Diagonal}
		Let \(\mathcal{B}\) be a \(C^*\)-subalgebra of a \(C^*\)-algebra \(\mathcal{A}\). We say \(\mathcal{B}\) is a \(C^*\)-diagonal of \(\mathcal{A}\) if \(\mathcal{B}\) is a Cartan subalgebra with the unique extension property; that is, every pure state of \(\mathcal{B}\) extends uniquely to a pure state of \(\mathcal{A}\).
	\end{defn}
    As a consequence of the work of Kumjian and Renault \cite{kum86, Ren08}, if $\G$ is a second-countable, locally compact, Hausdorff, topologically principal, étale groupoid, then $C(\G^{(0)})$ is a Cartan subalgebra of $C_r^*(\G)$. Moreover, if $\G$ is principal, then $C(\G^{(0)})$ is a $C^*$-diagonal in $C_r^*(\G)$.

 Next, we introduce cocycles and skew-product groupoids.
\begin{defn} 
Let $\Gamma$ be a discrete group, considered as a topological groupoid, and $\G$ be an \' etale groupoid. A cocycle is a continuous groupoid homomorphism $c: \G \to \Gamma$. 
\end{defn}
\begin{defn}[{\cite[Definition 1.6]{Renault80}}]
    Let $\G$ be an \' etale groupoid, and $c: \G\to \Gamma$ a cocycle. The skew-product groupoid $\G(c)$ is the set $\G\times \Gamma$ with the product topology and groupoid structure:
       $$r(g, \gamma) = (r(g), \gamma),$$
       $$ s(g,\gamma) = (s(g),  \gamma c(g)),$$
       $$(g, \gamma)(h, \gamma c(g)) = (gh, \gamma),\text{whenever $(g,h)$ are composable pair of $\G$, and }$$
       $$(g,\gamma)^{-1} =(g^{-1}, \gamma c(g)).$$
\end{defn}

\subsection{Deaconu-Renault groupoids}
In this subsection, we recall one important way of constructing groupoids for later use.

Let $X$ be a topological space. A partial local homeomorphism
$\sigma$ on $X$ is a homeomorphism between two open subsets of
$X$, denoted by $\operatorname{dom}(\sigma)$ and
$\operatorname{ran}(\sigma)$, respectively.

Let $\sigma_1$ and $\sigma_2$ be two partial local homeomorphisms on $X$. The composition $\sigma_1\circ\sigma_2$ is a partial local homeomorphism if \(
    \sigma_2^{-1}\bigl(
        \operatorname{dom}(\sigma_1)
        \cap \operatorname{ran}(\sigma_2)
    \bigr)
\) is non-empty. For a partial local
homeomorphism $\sigma$, we denote its $k$-fold iterate by
$\sigma^k$, with the conventions
\(
    \sigma^0=\operatorname{id}_X\) and \(\sigma^1=\sigma\).

Suppose that $X$ is second-countable, locally compact and Hausdorff. The \emph{Deaconu--Renault groupoid} \cite{Deaconu95, Renault00} associated with a partial local homeomorphism $\sigma$, denoted by $\Gamma(X,\sigma)$, is defined as
\begin{equation}
\Gamma(X,\sigma)
=
\left\{
    (x,n-m,y):
    \begin{array}{l}
        n,m\in\mathbb{N}_0,\quad
        x\in\operatorname{dom}(\sigma^n),\\
        y\in\operatorname{dom}(\sigma^m),\quad
        \sigma^n(x)=\sigma^m(y)
    \end{array}
\right\}
\end{equation} 
with
\[
  (x,k,y)(y,\ell,z)=(x,k+\ell,z),  \qquad (x,k,y)^{-1}=(y,-k,x)\]
  \[r(x,k,y)=x,\qquad \text{and}\qquad
    s(x,k,y)=y.
\]
The unit space 
\(
    \Gamma(X,\sigma)^{(0)}
    =
    \{(x,0,x):x\in X\}
\)
can be identified with $X$ through the correspondence $x\mapsto(x,0,x)$. $\Gamma(X,\sigma)$ is a second-countable, locally compact Hausdorff and \' etale groupoid with the topology generated by the
following family of subsets:
\begin{equation}
Z(U,n,m,V)
=
\bigl\{(x,n-m,y):\; x\in U,\ y\in V, \sigma^n(x)=\sigma^m(y)\bigr\},
\end{equation}
where $n,m\in\mathbb{N}_0$, $U$ and $V$ are open subsets of
$\operatorname{dom}(\sigma^n)$ and
$\operatorname{dom}(\sigma^m)$, respectively, such that
the restrictions $\sigma^n|_U$ and $\sigma^m|_V$ are
injective.
\subsection{Topological graphs and their $C^*$-algebras}
\begin{defn}
A topological graph $E = (E^0, E^1, r, s)$ consists of locally compact Hausdorff spaces $E^0$ and $E^1$, a continuous function $r : E^1 \rightarrow E^0$, and a local homeomorphism $s : E^1 \rightarrow E^0$.  Elements of $E^0$ and $E^1$ are called vertices and edges, respectively.
\end{defn}
 Let $E = (E^0, E^1, r, s)$ be a topological graph. Then $E^n$ consists of all paths $\alpha_1 \cdots \alpha_n$ such that $\alpha_i \in E^1$ and $s(\alpha_i) = r(\alpha_{i+1})$ for each $i = 1, \ldots, n-1$. Elements in $E^n$ are called \textit{paths of length $n$}. We define the \emph{finite path space} of $E$ by $E^* = \coprod_{n=0}^\infty E^n$. We equip each $E^n$ with the relative product topology and $E^*$ with the disjoint union topology. The extension of the range and source maps $r, s : E^* \rightarrow E^0$ is defined by
\[ r(\alpha_1 \cdots \alpha_n) = r(\alpha_1) \quad \text{and} \quad s(\alpha_1 \cdots \alpha_n) = s(\alpha_n). \]
Note that $r$ is continuous, and $s$ is a local homeomorphism.

Define the \emph{infinite path space} by
\[ E^\infty = \{ \alpha_1\alpha_2\alpha_3\cdots : \alpha_i \in E^1, \, s(\alpha_i) = r(\alpha_{i+1})  \text{ for every $i \in \mathbb{N}$} \}. \]
There exists a maximal open set $E^0_{\operatorname{reg}} \subseteq E^0$ such that $r$ restricts to a proper surjection $r^{-1}(E^0_{\operatorname{reg}}) \rightarrow E^0_{\operatorname{reg}}$.  Define $E^0_{\operatorname{sng}} = E^0 \setminus E^0_{\operatorname{reg}}$.  The elements of $E^0_{\operatorname{reg}}$ and $E^0_{\operatorname{sng}}$ are called \emph{regular} and \emph{singular} vertices, respectively.

Set
\[ E^n_{\operatorname{sng}} = \{ \alpha \in E^n : s(\alpha) \in E^0_{\operatorname{sng}} \},\quad E^n_{\operatorname{reg}} = \{ \alpha \in E^n : s(\alpha) \in E^0_{\operatorname{reg}} \},\]
and let $E^*_{\operatorname{sng}}$ and $E^*_{\operatorname{reg}}$ denote the sets of paths whose sources are singular and regular vertices, respectively. Define
\[ \partial E_n = E^0_{\operatorname{sng}} \cup \cdots \cup E^{n-1}_{{\operatorname{sng}}} \cup E^n \quad \text{and} \quad \partial E = E^*_{{\operatorname{sng}}} \cup E^\infty. \]
The spaces $\partial E$ and $\partial E_n$ carry natural locally compact Hausdorff topologies \cite{Schafhauser18}. Futhermore, \(\partial E\) is second-countable if $E^0$ and $E^1$ are second-countable. In this case, its topology is described below:
\begin{lem}[{c.f.\cite[Lemma 3.8]{KL17}}]\label{L:topology} Let \(E\) be a second-countable topological graph. Fix a sequence \((\mu^{(n)})_{n=1}^{\infty}\subseteq\partial E\) and an element \(\mu\in\partial E\). Then \(\mu^{(n)}\to\mu\) if and only if the following conditions hold:
\begin{enumerate}
    \item[(i)] \(r(\mu^{(n)})\to r(\mu)\);
    
\item[(ii)] For every \(i\) with \(1\leq i\leq |\mu|\) and \(i\neq\infty\), there exists \(N\geq1\) such that, whenever \(n\geq N\), we have \(|\mu^{(n)}|\geq i\) and
\(
(\mu^{(n)}_1,\ldots,\mu^{(n)}_i)
\longrightarrow
(\mu_1,\ldots,\mu_i)\);

\item[(iii)] If \(|\mu|<\infty\), then for every compact set \(K\subseteq E^1\), the set
\[
\bigl\{n\in\mathbb N:
|\mu^{(n)}|>|\mu|
\text{ and }
\mu^{(n)}_{|\mu|+1}\in K
\bigr\}
\]
is finite.\end{enumerate}

\end{lem}
\begin{defn}[\cite{Katsura08}]
Let $E=(E^0,E^1,r,s)$ be a topological graph 
with non-compact $E^0$. 
For $w\in E^0$, 
we define a topological graph 
$\tilde{E}_w=(\tilde{E}^0,E^1\amalg \tilde{E}^0,r_w, s_w)$ 
where 
$\tilde{E}^0=E^0\cup\{\infty\}$ 
is the one-point compactification of $E^0$,  
and two maps 
$r_w, s_w\colon E^1\amalg \tilde{E}^0\to \tilde{E}^0$ 
are defined by 
\[
s_w|_{E^1}=s, \quad 
s_w|_{\tilde{E}^0}=\operatorname{id}_{\tilde{E}^0}, \quad 
r_w|_{E^1}=r, \quad \text{and }\quad r_w(\tilde{E}^0)=\{w\}.
\]
\end{defn}
Next, we establish a relationship between the covering dimensions of the finite path spaces \(\tilde{E}_w^n\) of length $n$ and the vertex space \(E^0\). 
\begin{lem}\label{L:dim}
    Let \(E=(E^0,E^1,r,s)\) be a topological graph such that 
    \begin{enumerate}
        \item[(i)] \(E^0\) is a non-compact, separable, and metrizable space, and
        \item[(ii)] \(E^1\) is separable locally compact metrizable space.
    \end{enumerate}
     Then, for every \(w\in E^0\) and \(n\in \mathbb{N}_0\),
\[
\dim (\tilde{E}_w^* )=\dim (E^0)= \dim (\tilde{E}_w^n ).
\]
Moreover, $\dim(\partial \tilde{E}_w) \le \dim(E^0)$.
\end{lem}
\begin{proof}
Consider the local homeomorphism $s_w: \tilde{E}_w^* \rightarrow \tilde{E}_w^0$. Then $s_w$ is also surjective. To see this, for any $\nu \in \tilde{E}_w^0 = E^0 \cup \{\infty\}$ and $n\ge 1$, the path $(\underbrace{w,\ldots,w}_{(n-1)\text{ times}},\nu)$ belongs to $\tilde{E}_w^n$ and satisfies
\[ s_w(w,\ldots,w,\nu)=s_w(\nu)=\nu. \]
Local homeomorphism of $s_w$ ensures it is an open map with $s_w^{-1}(\nu)$ a countable fibre for each $\nu\in \tilde{E}_w^0$. Combining \cite[Theorem 1.12.8]{Engelking77} and \cite[Theorem 4.1.3]{Engelking77}, we get $\dim (\tilde{E}_w^*)= \dim (\tilde{E}_w^0)=\dim (E^0)$. Similar arguments hold for $n\ge 1$ with the restriction of $s_w$. 

By the definition of \((\tilde{E}_w)_{\mathrm{sng}}^k\) for \(k\geq 0\) and \cite[Corollary 3.1.20]{Engelking77}, we have
\(
\dim\bigl((\tilde{E}_w)_{\mathrm{sng}}^k\bigr)
\leq \dim(\tilde{E}_w^k)
= \dim(E^0)
\). By Lemma \(\ref{L:topology}\), the subspaces \((\tilde{E}_w)_{\mathrm{sng}}^k\) and \(\tilde{E}_w^n\) are closed in \(\partial E_w^n\) for \(0\leq k\leq n-1\). Applying \cite[Proposition 3.1.7]{Engelking77}, we obtain
\[
\dim(\partial \tilde{E}_w^n)\leq \dim(E^0).
\]
Now regard \(\partial \tilde{E}_w\) as the inverse limit of the spaces \(\partial \tilde{E}_w^n\), as in \cite[Proposition 3.3]{Schafhauser18}. It follows from \cite[Theorem 1.13.4]{Engelking77} that
\[
\dim(\partial \tilde{E}_w)\leq \dim(E^0).
\]
Hence the result follows.
\end{proof}
  Associated with a topological graph $E=(E^0,E^1,r, s)$ is a $C^*$-correspondence $C_d(E^1)$ over $C_0(E^0)$ defined by 
\[
C_d(E^1)
=\{\xi\in C(E^1)\mid \langle \xi, \xi\rangle \in C_0(E^0)\}, 
\]
where the inner product $\langle \cdot, \cdot\rangle$ is defined by 
\[
\langle \xi, \eta\rangle(x)=\sum_{e\in s^{-1}(x)}\overline{\xi(e)}\eta(e)
\]
for $\xi,\eta\in C_d(E^1)$ and $x\in E^0$, 
and the left and right actions are defined by 
\[
(f \xi g)(e)=f(r(e))\xi(e)g(s(e)) 
\]
for $f,g\in C_0(E^0)$, $\xi\in C_d(E^1)$ and $e\in E^1$. The left action defines a $^*$-homomorphism $\pi_r$ 
from $C_0(E^0)$ to $\mathcal{L}(C_d(E^1))$ 
of all adjointable operators on the Hilbert $C_0(E^0)$-module $C_d(E^1)$ 
such that $\pi_r(f)\xi=f\xi$. 

The restriction of $\pi_r$ to the ideal $C_0(E^0_{\operatorname{reg}} )$ 
is an injection into the ideal $\mathcal{K}(C_d(E^1))$ of $\mathcal{L}(C_d(E^1))$, which is the closed span of the operators $\theta_{\xi,\eta}\in \mathcal{L}(C_d(E^1))$ 
for $\xi,\eta\in C_d(E^1)$ 
defined by $\theta_{\xi,\eta}(\zeta)=\xi\langle \eta, \zeta \rangle$ (see \cite{Katsura08} for details). 

\begin{defn}[{\cite[Definition 1.3]{Katsura08}}]
For a topological graph $E$, 
the $C^*$-algebra $\mathcal{O}(E)$ is the universal $C^*$-algebra generated by the images of a $^*$-homomorphism $t^0\colon C_0(E^0)\to\mathcal{O}(E)$ 
and a linear map $t^1\colon C_d(E^1)\to\mathcal{O}(E)$ satisfying 
\begin{enumerate}
\item $t^1(\xi)^*t^1(\eta)=t^0(\langle \xi, \eta \rangle)$ for $\xi,\eta\in C_d(E^1)$, 
\item $t^0(f)t^1(\xi)=t^1(\pi_r(f)\xi)$ 
for $f\in C_0(E^0)$ and $\xi\in C_d(E^1)$,
\item $t^0(f)=\varphi(\pi_r(f))$ for $f\in C_0(E^0_{\operatorname{reg}} )$, 
\end{enumerate}
where $\varphi\colon \mathcal{K}(C_d(E^1))\to \mathcal{O}(E)$ is the $^*$-homomorphim defined by $\varphi(\theta_{\xi,\eta})=t^1(\xi)t^1(\eta)^*$ 
for $\xi,\eta\in C_d(E^1)$. 
\end{defn}
We now discuss the covering dimension of the unit space of the Deaconu-Renault groupoid associated with Katsura's topological graph models of Kirchberg algebras.
\begin{lem}\label{L:kat_dim}
    Let $A$ be a unital UCT Kirchberg algebra. Then, there exists an amenable, topologically principal, second countable, locally compact Hausdorff, \'etale Deaconu-Renault gropoid $\G$ whose unit space has covering dimension at most one such that $A\cong C^*_r (\G)$.
\end{lem}
\begin{proof}
By \cite[Proposition 4.12]{Katsura08}, there exists a topological graph $E=(E^0, E^1 , r, s)$ with $E^0= \mathbb{N}_{0} \times \mathbb{T}$, $w=(1,1)\in E^0$, and
\[
(K_0 (\mathcal{O}(\tilde{E}_w)), [1], K_1(\mathcal{O}(\tilde{E}_w)) \cong (K_0 (A), [1_A], K_1(A)).
\]
Using the Kirchberg–Phillips classification result \cite{Kirchberg95, Phillips00}, we get $A\cong \mathcal{O}(\tilde{E}_w)$. We obtain the required Deaconu--Renault groupoid $\G:= \Gamma(\partial \tilde{E}_w,\sigma)$ such that $\mathcal{O}(\tilde{E}_w) \cong C_r^{*}(\G)$ by \cite[Theorem 5.2]{Yeend06}. It follows from Lemma \ref{L:dim} that $$\dim(\partial \tilde{E}_w) \le \dim(E^0) = 1.$$
We're done.
\end{proof}

\section{Twisted products of groupoids \texorpdfstring{$\htf$}{} and their \texorpdfstring{$C^*$-algebras}{}}\label{sec:twisted}
In this section, we recall the construction of the twisted product of groupoids introduced in \cite{BCSA16} and establish a realization of the associated groupoid $C^*$-algebra as a corner of a crossed product $C^*$-algebra.
\begin{defn}\label{defn:twisted}
Let $G$ and $H$ be groupoids, let $c\colon H\to\mathbb{Z}$ be a cocycle, and let $\alpha\colon G\to G$ be an algebraic automorphism. By the twisted product groupoid $\htf$ associated to $c$ and $\alpha$, we mean the set $H\times G$ equipped with the following groupoid structure:
\[
(H\times G)^{(0)}=H^{(0)}\times G^{(0)},
\]
with range and source maps
\[
r(h,g)=\bigl(r(h),r(g)\bigr),
\qquad
s(h,g)=\bigl(s(h),\alpha^{c(h)}(s(g))\bigr).
\]
For $(h_1,g_1),(h_2,g_2)\in H\times G$ satisfying
\[
s(h_1,g_1)=r(h_2,g_2),
\]
the multiplication is defined by
\[
(h_1,g_1)(h_2,g_2)
=
\bigl(h_1h_2,g_1\alpha^{-c(h_1)}(g_2)\bigr),
\]
and the inverse is given by
\[
(h,g)^{-1}
=
\bigl(h^{-1},\alpha^{c(h)}(g^{-1})\bigr).
\]
\end{defn}

In \cite[Lemma 3.2]{BCSA16}, Brown et al. proved that $\htf$ is a locally compact Hausdorff, second-countable, \'etale, and ample groupoid whenever $H$ and $G$ have these properties and $\alpha$ is a groupoid automorphism. In particular, $\htf$ is $H\times G$ as a topological space.
\begin{ex}\label{E:D-T}
    Let $X$ be a locally compact space, and $\sigma: X\to X$ a local homemomorphism. Suppose $\alpha:Y \to Y$ is a homeomorphism of a locally compact space $Y$. 
    
    Consider the Deaconu--Renault groupoid $H:= \Gamma(X,\sigma)$ associated with $(X,\sigma)$. Notice that the equivalence relation $ G:=\{(x,x): x\in X\}$ endowed with the relative topology inherited from $X\times X$ is an \' etale groupoid. 
    Notice that $\alpha : G \to G$ defined by $\alpha(x,x)= (\alpha(x), \alpha(x))$ is a groupoid automorphism.

    The Deaconu--Renault groupoid $\Gamma(X\times Y, \sigma \times \alpha)$ is isomorphic to the twisted product groupoid $\htf$, where $c:H\to \ZZ$ is the natural cocycle defined by $c(x,n,y)= n$. To see this, consider the isomorphism $$\Psi : \Gamma(X\times Y, \sigma \times \alpha) \to \htf$$
    defined by $\Psi((x,u), n-m, (y,v)) = ((x, n-m, y), (u,u))$. 
\end{ex}
\begin{rmk}\label{R:groupoid_comp}
    Let $E=(E^0,E^1,r,s)$ be a topological graph. Assume that
    $E^0$ and $E^1$ are compact, and that $r:E^1\to E^0$
    is surjective. Let $X$ be a compact Hausdorff space, and
     $\rho:X\to X$ a homeomorphism.
    It follows from \cite[Theorem 4]{Katsura09} and
    \cite[Lemma 3.3]{ES26a} that the Deaconu--Renault groupoid
    associated with the topological graph $E\times_\rho X$
    considered in \cite{ES26a} is
    $\Gamma(E^\infty\times X,\sigma_E\times\rho)$, where
    $\Gamma(E^\infty,\sigma_E)$ denotes the Deaconu--Renault
    groupoid associated with $E$ (see also \cite[Corollary 5.4]{ES26b}).
    Consequently, this groupoid can be realized as a twisted
    product groupoid by Example \ref{E:D-T}.
\end{rmk}
Next, we state a lemma that is well known to experts, but we state it here for later use and to emphasize the unital case.

\begin{lem}[{cf. \cite[Proposition 3.7]{KP99}}]\label{T:crossed_rn}
Let $\mathcal{G}$ be an amenable countable \' etale groupoid, $\Gamma$ be a countable discrete group, and $c:\mathcal{G}\to \Gamma$ be a cocycle. Let $\beta$ be the
action of $\Gamma$ on the skew-product groupoid $\mathcal{G}(c)$ defined by
$\beta_s(x,t)=(x,st)$ for $x\in\mathcal{G}$ and $s,t\in \Gamma$. Then
\[
C^*(\mathcal{G})\otimes\mathcal{K}(\ell^2(\Gamma))
\cong
C^*(\mathcal{G}(c))\rtimes_\beta \Gamma,
\]
where $\beta$ also denotes the induced action of $\Gamma$ on
$C^*(\mathcal{G}(c))$. 

Moreover, if $\mathcal{G}^{(0)}$ is compact, there is a unital isomorphism
\[
    C^*(\mathcal{G})
    \cong
    p\bigl(C^*(\mathcal{G}(c))\rtimes_\beta \Gamma\bigr)p,
\]
where $p$ is the full projection in
$C_c(\Gamma,C^*(\mathcal{G}(c)))$ given by
\[
    p(t)=
    \begin{cases}
        1_{\mathcal{G}^{(0)}}\times 1_{\Gamma}, & t=1_{\Gamma},\\
        0, & t\neq 1_{\Gamma}.
    \end{cases}
\]
\end{lem}

\begin{proof}
Let $\mathcal{I}$ be the complete equivalence relation on $\Gamma$, regarded as a discrete groupoid. By \cite[Proposition 3.7]{KP99},
the map
\[
\phi:\mathcal{G}(c)\rtimes_{\beta}\Gamma
\to\mathcal{G}\times\mathcal{I},\qquad
\phi([(x,s),t])=[(x,(s,t^{-1}sc(x)))]
\]
is a groupoid isomorphism, and
\[
C^*(\mathcal{G})\otimes\mathcal{K}(\ell^2(\Gamma))
\cong
C^*(\mathcal{G}(c))\rtimes_{\beta}\Gamma.
\]

As in \cite[Propositin 5.1]{KQR01}, define a $^*$-isomorphism
\[
    \Phi:C^*(\mathcal{G}(c)\rtimes_{\beta}\Gamma)
    \cong C^*(\mathcal{G}(c))\rtimes_{\beta}\Gamma
\]
as follows. For $f\in C_c(\mathcal{G}(c)\rtimes_{\beta}\Gamma)$, let
$\Phi(f)\in C_c(\Gamma,C_c(\mathcal{G}(c)))\subseteq C_c(\Gamma,C^*(\mathcal{G}(c)))$ be given by
\[
    \Phi(f)(t)(a)=f(a,t),\qquad t\in\Gamma,\ a\in\mathcal{G}(c).
\]
Let $\widetilde{\phi}$ denote the $^*$-isomorphism induced by $\phi$. Then
\[
    \theta:=\Phi\circ\widetilde{\phi}^{-1}:
    C^*(\mathcal{G}\times\mathcal{I})
    \to C^*(\mathcal{G}(c))\rtimes_{\beta}\Gamma
\]
is an isomorphism given by
\[
    \theta(F)(t)(x,s)
    =F([(x,(s,t^{-1}sc(x)))]),
    \qquad F\in C_c(\mathcal{G}\times\mathcal{I}).
\]

Now assume that $\mathcal{G}^{(0)}$ is compact. Then
$U=\mathcal{G}^{(0)}\times\{(1_{\Gamma},1_{\Gamma})\}$ is a full compact open subset of
$(\mathcal{G}\times\mathcal{I})^{(0)}$. Moreover, $\theta(1_U)=p$ is a full projection, where
\begin{equation*}
    p(t)=
    \begin{cases}
        1_{\mathcal{G}^{(0)}\times\{1_{\Gamma}\}}, & t=1_{\Gamma},\\
        0, & t\neq 1_{\Gamma}.
    \end{cases}
\end{equation*}
Define a $^*$-isomorphism
\[
\psi:C^*(\mathcal{G})\to 1_UC^*(\mathcal{G}\times\mathcal{I})1_U
\]
by
\[
\psi(f)(g,r)=
\begin{cases}
    f(g), & r=(1_{\Gamma},1_{\Gamma}),\\
    0, & r\neq(1_{\Gamma},1_{\Gamma}).
\end{cases}
\]
Then
\[
\Psi:=\theta\circ\psi:
C^*(\mathcal{G})\to
p\bigl(C^*(\mathcal{G}(c))\rtimes_\beta\Gamma\bigr)p
\]
is a $^*$-isomorphism satisfying
$\Psi(1_{\mathcal{G}^{(0)}})=p$.
Hence the conclusion follows.
\end{proof}

In what follows, we identify the skew-product groupoid of a cocycle induced by $c$ with some product of two groupoids.
\begin{prop}\label{prop:skew-prod-realisation}
Let $G$ and $H$ be locally compact, Hausdorff, \' etale groupoids, let
$\alpha:G\to G$ be an automorphism, and $c:H\to\mathbb{Z}$ be a
cocycle. Let $M:=\htf$ and define $\widetilde{c}:M\to\mathbb{Z}$ by
$\widetilde{c}(h,g)=c(h)$. Then $\widetilde{c}$ is a cocycle, and
\[
M(\widetilde{c})\cong H(c)\times G
\]
via the map
\[
\Theta(h,g,m)=((h,m),\alpha^{-m}(g)).
\]
\end{prop}
\begin{proof}
Define
\[
    \Theta:M(\widetilde c)\to H(c)\times G,
    \qquad
    \Theta(h,g,m)=((h,m),\alpha^{-m}(g)).
\]

We first verify that $\Theta$ preserves composability. Suppose
\[
(h_1,g_1,m)(h_2,g_2,m+c(h_1))
\]
is defined in $M(\widetilde c)$. Then
\[
\Theta(h_1,g_1,m)
=
((h_1,m),\alpha^{-m}(g_1))
\]
and
\[
\Theta(h_2,g_2,m+c(h_1))
=
((h_2,m+c(h_1)),\alpha^{-m-c(h_1)}(g_2))
\]
are composable in $H(c)\times G$.

Note that
\begin{align*}
(h_1,g_1,m)(h_2,g_2,m+c(h_1))
&=
(h_1h_2,
g_1\alpha^{-c(h_1)}(g_2),
m).
\end{align*}
Therefore,
\begin{align*}
\Theta((h_1,g_1,m)(h_2,g_2,m+c(h_1)))
&=
((h_1h_2,m),
\alpha^{-m}(g_1\alpha^{-c(h_1)}(g_2)))\\
&=
((h_1h_2,m),
\alpha^{-m}(g_1)
\alpha^{-m-c(h_1)}(g_2)).
\end{align*}

On the other hand,
\begin{align*}
\Theta(h_1,g_1,m)\Theta(h_2,g_2,m+c(h_1))
&=
((h_1h_2,m),
\alpha^{-m}(g_1)
\alpha^{-m-c(h_1)}(g_2)),
\end{align*}
agrees with the previous computation. Thus $\Theta$ preserves multiplication and hence is a groupoid homomorphism.

Let $\gamma:H(c)\times G\to M(\widetilde c)$
be defined by 
\[
    \gamma((h,m),g)=(h,\alpha^m(g),m).
\]
Then
\[
\gamma\circ\Theta=\operatorname{id}_{M(\widetilde c)}
\qquad\text{and}\qquad
\Theta\circ\gamma=\operatorname{id}_{H(c)\times G}.
\]
Thus $\gamma=\Theta^{-1}$. The continuity of $\Theta$ and $\Theta^{-1}$ follows from the product topology on $M(\tilde {c}) $ and $H(c) \times G$ as well as the discrete topology of $\ZZ$. Hence $\Theta$ is a groupoid isomorphism.
\end{proof}
\begin{cor}
Keep the same notation as in Proposition \ref{prop:skew-prod-realisation}. Let $\beta$ be the
action of $\mathbb{Z}$ on $M(\widetilde c)$ given by
\[
    \beta_n(h,g,m)=(h,g,m+n)
    \quad\text{for all } (h,g)\in M,\quad m,n\in\mathbb{Z}.
\]
Then we have the following isomorphism of semi-direct product groupoids
\[
    M(\widetilde c)\rtimes_{\beta}\mathbb{Z}
    \cong
    (H(c)\times G)\rtimes_{\gamma\times\alpha^{-1}}\mathbb{Z},
\]
where $\gamma$ is the canonical $\mathbb{Z}$-action on $H(c)$ given by
\[
    \gamma_n(h,m)=(h,m+n).
\]
\end{cor}

\begin{proof}
Let $\Theta$ be as in Proposition \ref{prop:skew-prod-realisation}. For $((h,m),g)\in H(c)\times G$,
we have
\begin{align*}
\Theta\beta_n\Theta^{-1}((h,m),g)
&=
\Theta(h,\alpha^m(g),m+n)\\
&=
((h,m+n),\alpha^{-(m+n)}(\alpha^m(g)))\\
&=
((h,m+n),\alpha^{-n}(g)).
\end{align*}
Thus
\begin{equation} \label{E:intertwining}
    \Theta\beta_n\Theta^{-1}
    =
    (\gamma\times\alpha^{-1})_n.
\end{equation}
Hence the actions $\beta$ and $\gamma\times\alpha^{-1}$ are conjugate. Therefore,
\[
    M(\widetilde c)\rtimes_\beta\mathbb Z
    \cong
    (H(c)\times G)\rtimes_{\gamma\times\alpha^{-1}}\mathbb Z
\]
via the groupoid isomorphism
\(
    \widehat{\Theta}(r,n)
    =
    (\Theta(r),n).
\)
\end{proof}
Next, we establish a relationship between the full groupoid $C^*$-algebra of a twisted product of groupoids and a corner of a suitable crossed product $C^*$-algebra.

\begin{thm}\label{T:htf_crossed_rn}
Let $M$ and $\widetilde c$ be as in Proposition \ref{prop:skew-prod-realisation}. Suppose that $M$ is
amenable. Then
\[
    C^*(M)\otimes\mathcal{K}(\ell^2(\mathbb{Z}))
    \cong
    \bigl(C^*(H(c))\otimes C^*(G)\bigr)
    \rtimes_{\gamma\otimes\alpha^{-1}}\mathbb{Z},
\]
where $\gamma$ is the action of $\mathbb{Z}$ on $C^*(H(c))$ induced by
\[
    \gamma_n(r,m)=(r,m+n),
\]
and $\alpha$ also denotes the induced action of $\alpha$ on $C^*(G)$.

If $M^{(0)}$ is compact, then there is a unital isomorphism
\[
    C^*(M)
    \cong
    q\left(
    \bigl(C^*(H(c))\otimes C^*(G)\bigr)
    \rtimes_{\gamma\otimes\alpha^{-1}}\mathbb{Z}
    \right)q,
\]
where $q$ is a full projection of $ C_c\left(\mathbb{Z},C^*(H(c))\otimes C^*(G)\right)$ given by
\[
    q(t)=
    \begin{cases}
        1_{H^{(0)}\times\{0\}}\otimes 1_{G^{(0)}}, & t=0,\\
        0, & t\neq 0.
    \end{cases}
\]
\end{thm}

\begin{proof}
Let
\[
    \iota:
    C^*(H(c))\otimes C^*(G)
    \longrightarrow
    C^*(H(c)\times G)
\]
be the canonical isomorphism induced by the product groupoid, given on
elementary tensors by
\[
    \iota(f\otimes g)((h,m),x)
    =
    f(h,m)g(x).
\]
Note that $\iota$ is equivariant in the sense that
\[
    \iota(\gamma_n\otimes\alpha^{-n})
    =
    (\gamma_n\times\alpha^{-n})\iota,
    \qquad n\in\mathbb Z.
\]

Let $\widetilde\Theta$ be the isomorphism induced by the groupoid
isomorphism $\Theta$ in Proposition \ref{prop:skew-prod-realisation}:
\[
    \widetilde\Theta:
    C^*(M(\widetilde c))
    \longrightarrow
    C^*(H(c)\times G),
    \qquad
    \widetilde\Theta(f)=f\circ\Theta^{-1}.
\]
Define a $^*$-isomorphism
\[
    \Lambda
    :=
    \iota^{-1}\circ\widetilde\Theta:
    C^*(M(\widetilde c))
    \longrightarrow
    C^*(H(c))\otimes C^*(G).
\]

We claim that $\Lambda$ intertwines the actions $\beta$ and
$\gamma\otimes\alpha^{-1}$. For this, first observe from 
\eqref{E:intertwining} that 
\[
    \widetilde\Theta\beta_n
    =
    (\gamma_n\times\alpha^{-n})\widetilde\Theta,
    \qquad n\in\mathbb Z.
\]
Therefore,
\begin{align*}
    \Lambda\beta_n
    &=
    \iota^{-1}\widetilde\Theta\beta_n\\
    &=
    \iota^{-1}(\gamma_n\times\alpha^{-n})\widetilde\Theta\\
    &=
    (\gamma_n\otimes\alpha^{-n})\iota^{-1}\widetilde\Theta\\
    &=
    (\gamma_n\otimes\alpha^{-n})\Lambda.
\end{align*}
Thus
\[
    \Lambda\beta_n\Lambda^{-1}
    =
    \gamma_n\otimes\alpha^{-n}.
\]
Therefore $\Lambda$ induces an isomorphism
\[
    \Lambda\rtimes\mathbb Z:
    C^*(M(\widetilde c))\rtimes_\beta\mathbb Z
    \longrightarrow
    \bigl(C^*(H(c))\otimes C^*(G)\bigr)
    \rtimes_{\gamma\otimes\alpha^{-1}}\mathbb Z.
\]
On the dense subalgebra
$C_c(\mathbb Z,C_c(M(\widetilde c)))$, it is given by
\[
    \bigl((\Lambda\rtimes\mathbb Z)(F)\bigr)(n)
    =
    \Lambda(F(n)),
    \qquad n\in\mathbb Z.
\]

Since $M$ is amenable, Lemma \ref{T:crossed_rn} applied to the cocycle
$\widetilde c:M\to\mathbb Z$ gives an isomorphism
\[
    \Psi:
    C^*(M)\otimes\mathcal{K}(\ell^2(\mathbb Z))
    \longrightarrow
    C^*(M(\widetilde c))\rtimes_\beta\mathbb Z.
\]
Hence the composition
\[
    (\Lambda\rtimes\mathbb Z)\circ\Psi:
    C^*(M)\otimes\mathcal{K}(\ell^2(\mathbb Z))
    \longrightarrow
    \bigl(C^*(H(c))\otimes C^*(G)\bigr)
    \rtimes_{\gamma\otimes\alpha^{-1}}\mathbb Z
\]
is the required isomorphism.

Suppose now that $M^{(0)}$ is compact. By Lemma \ref{T:crossed_rn}, there is a unital
isomorphism
\[
    \rho:
    C^*(M)
    \longrightarrow
    p\bigl(C^*(M(\widetilde c))\rtimes_{\beta}\mathbb Z\bigr)p,
\]
where
\[
    p(t)=
    \begin{cases}
        1_{M^{(0)}\times\{0\}}, & t=0,\\
        0, & t\neq 0.
    \end{cases}
\]

Since $M^{(0)}=H^{(0)}\times G^{(0)}$ and
\[
    \Theta(u,v,0)=((u,0),v),
\]
we have
\[
    \widetilde\Theta
    \left(1_{M^{(0)}\times\{0\}}\right)
    =
    1_{H^{(0)}\times\{0\}\times G^{(0)}}.
\]
By the definition of $\iota$,
\[
    \iota
    \left(
        1_{H^{(0)}\times\{0\}}\otimes1_{G^{(0)}}
    \right)
    =
    1_{H^{(0)}\times\{0\}\times G^{(0)}}.
\]
Consequently,
\[
    \Lambda
    \left(1_{M^{(0)}\times\{0\}}\right)
    =
    1_{H^{(0)}\times\{0\}}\otimes1_{G^{(0)}}.
\]
It follows that
\[
    (\Lambda\rtimes\mathbb Z)(p)=q,
\]
where
\[
    q(t)=
    \begin{cases}
        1_{H^{(0)}\times\{0\}}\otimes1_{G^{(0)}}, & t=0,\\
        0, & t\neq 0.
    \end{cases}
\]
Thus the isomorphism
\(
    (\Lambda\rtimes\mathbb Z)\circ\rho
\)
maps $1_{M^{(0)}}$ to $q$.
\end{proof}
\section{Structural properties of \texorpdfstring{$\htf$}{the twisted product groupoid}}\label{sec:structure}

In this section, we begins with generalizing \cite[Lemma 3.5]{BCSA16} to establish a sufficient and necessary condition for the amenability of twisted product groupoids.
\begin{prop} \label{lem:amenable}
	Let $G$ and $H$ be locally compact Hausdorff \'etale groupoids, and let $\alpha$ be an automorphism of $G$, and $c: H\to Z$ be a cocycle. Then $\htf$ is amenable if and only if both $G$ and $H$ are amenable. In this case $C^*(\htf)\cong C^*_{r}(\htf)$ is nuclear and belongs to the UCT class.
\end{prop}
\begin{proof}
	Assume first that $G$ and $H$ are amenable. Define $\tilde{c}:\htf \to \ZZ$ by
	$\tilde{c}(h,g)=c(h)$. Then $\tilde{c}$ is a cocycle. By
	\cite[Proposition~9.3]{spielberg14},
	it suffices to prove that $\tilde{c}^{-1}(0)$ is amenable.
    
	Note that $\tilde{c}^{-1}(0)\cong c^{-1}(0)\times G$ as topological groupoids. Since the product of
	amenable groupoids is amenable and $G$ is amenable, it remains to check that
	$c^{-1}(0)$ is amenable. Because $c^{-1}(0)$ is a closed subgroupoid of the amenable
	\'etale groupoid $H$, it is amenable by \cite[Proposition~10.1.14]{SSW20}. Hence
	$\tilde{c}^{-1}(0)$ is amenable, and therefore $\htf$ is amenable.
	
	Conversely, suppose that $\htf$ is amenable. Then $\tilde{c}^{-1}(0)$ is amenable by \cite[Proposition~10.1.14]{SSW20}. Fix $x\in H^{(0)}$ and $y\in G^{(0)}$. Since $c$ vanishes on units, $\{x\}\times G$ is a closed subgroupoid of $\tilde{c}^{-1}(0)$, isomorphic to $G$ via $g\mapsto(x,g)$. Likewise, since $c(h)=0$ for every $h\in c^{-1}(0)$, $c^{-1}(0)\times\{y\}$ is a closed subgroupoid of $\tilde{c}^{-1}(0)$, isomorphic to $c^{-1}(0)$ via $h\mapsto(h,y)$. Hence both subgroupoids are amenable by \cite[Proposition~10.1.14]{SSW20}. Applying \cite[Proposition~9.3]{spielberg14} again, we deduce that $H$ is amenable. Thus both $G$ and $H$ are amenable.
	
If $\htf$ is amenable, then $C^*(\htf)\cong C_r^*(\htf)$ by \cite[Proposition~6.1.18]{DR20}. Moreover, $C_r^*(\htf)$ is nuclear by \cite[Theorem~10.1.5]{SSW20} and belongs to the UCT class by \cite[Theorem~10.1.7]{SSW20}.
\end{proof}
\begin{prop}\label{prop:minimal}
Let $G$ and $H$ be locally compact, Hausdorff, \'etale groupoids, 
$\alpha\colon G\to G$ be a groupoid automorphism, and $c\colon H\to\mathbb{Z}$ be a cocycle. Suppose that at least one of the
following conditions holds:
\begin{enumerate}
    \item[(A)] $H$ and $G$ are minimal.

    \item[(B)]
    \begin{enumerate}
        \item[(i)] For every $x\in H^{(0)}$ and every open set
        $U\subseteq H^{(0)}$, there exists $n\in\mathbb{Z}$ such that
        \[
        \{m\in\mathbb{Z}:m\leq n\}\subseteq C(x,U),
        \]
        where
        \[
        C(x,U):=\{c(h):h\in H,\ r(h)=x,\ s(h)\in U\};
        \]

        \item[(ii)] For every $y\in G^{(0)}$, the set
        \(
        \bigcup_{n\leq 0}\alpha^n([y])
        \)
        is dense in $G^{(0)}$.
    \end{enumerate}
\end{enumerate}
Then the groupoid $\htf$ is minimal. In particular, if $G$ is minimal and {\rm (B)(i)} holds, then $\htf$ is
minimal.
\end{prop}

\begin{proof}
Fix $(x,y)\in H^{(0)}\times G^{(0)}$, and let
$W\times V$ be a basic open neighbourhood of $(x,y)$ in
$H^{(0)}\times G^{(0)}$. We show that there exists
$\xi\in\htf$ such that
\[
r(\xi)=(x,y)
\qquad\text{and}\qquad
s(\xi)\in W\times V.
\]

Suppose that $H$ and $G$ are minimal. By the minimality of $H$, there exists
$h\in H$ such that
\[
r(h)=x,\qquad s(h)\in W.
\]
Since $G$ is minimal, $[y]$ is dense in $G^{(0)}$. As $\alpha^{c(h)}$ is an
automorphism of $G$, the set $\alpha^{c(h)}([y])$ is also dense in
$G^{(0)}$. Hence there exists $\gamma\in G$ such that
\[
r(\gamma)=y,\qquad
\alpha^{c(h)}(s(\gamma))\in V.
\]
Hence, $\xi =(h, \gamma)$ works for this case.

Now, suppose that condition {\rm (B)} holds. Apply {\rm (B)(i)} to $x$ and $W$.
Thus, there exists $n\in\mathbb{Z}$ such that
\[
\{m\in\mathbb{Z}:m\leq n\}\subseteq C(x,W).
\]
By {\rm (B)(ii)}, the set
\(
\bigcup_{m\leq n}\alpha^m([y])
\)
is dense in $G^{(0)}$ for every $n\in \ZZ$. Indeed,
\[
\bigcup_{m\leq n}\alpha^m([y])
=
\alpha^n\left(\bigcup_{k\leq 0}\alpha^k([y])\right),
\]
and $\alpha^n$ is a homeomorphism of $G^{(0)}$.

Consequently, there exist $m\leq n$ and $\gamma\in G$ such that
\[
r(\gamma)=y,\qquad
\alpha^m(s(\gamma))\in V.
\]
Since $m\in C(x,W)$, there exists $h\in H$ such that
\[
r(h)=x,\qquad s(h)\in W,\qquad c(h)=m.
\]

In either case, set $\xi:=(h,\gamma)$. Then
\[
r(\xi)=(r(h),r(\gamma))=(x,y),
\]
while
\[
s(\xi)
=
\bigl(s(h),\alpha^{c(h)}(s(\gamma))\bigr)
\in W\times V.
\]
Thus every orbit in $\htf^{(0)}=H^{(0)}\times G^{(0)}$ is dense, and hence
$\htf$ is minimal.

Finally, suppose that $G$ is minimal and {\rm (B)(i)} holds. Since $[y]$ is
dense in $G^{(0)}$ for every $y\in G^{(0)}$, condition {\rm (B)(ii)} follows
immediately. Hence condition {\rm (B)} holds, and therefore $\htf$ is
minimal.
\end{proof}
Following \cite[Remark 5.2]{SSW20}, topological principality of both $G$ and $H$ is sufficient for $\htf$ to be topologically principal. Indeed, suppose $G^u_u = \{u\}$ and $H^x_x = \{x\}$, and let
$(h,g) \in (\htf)^{(x,u)}_{(x,u)}$. Then $s(h) = r(h) = x$ and
$\alpha^{c(h)}(s(g)) = r(g) = u$. Consequently, $h \in H^x_x = \{x\}$, so $c(h) = 0$. It then follows that $s(g) = r(g) = u$, and hence $g \in G^u_u = \{u\}$. Thus $(h,g) = (x,u) \in (\htf)^{(0)}$. Since both $H$ and $G$ are topologically principal, the set of units with trivial isotropy is dense in both $H^{(0)}$ and $\go$, and hence dense in $H^{(0)} \times \go = (\htf)^{(0)}$. Therefore $\htf$ is topologically principal.

To obtain principality of $\htf$, we impose extra conditions on $c$, $\alpha$, and $G$.
\begin{prop}\label{prop:princ}
Let $G$ and $H$ be locally compact, Hausdorff, \'etale groupoids, $\alpha\colon G\to G$
be an automorphism, and $c\colon H\to\ZZ$ be a cocycle satisfying
\begin{equation}\label{eq:cycf}
	\operatorname{Ker}(c|_{\operatorname{Iso}(H)}) = H^{(0)}.
\end{equation}
Assume that
\begin{enumerate}
	\item $G$ is principal;
	\item $\alpha$ induces a free action of $\ZZ$ on the orbit space of $G$, in the sense that
	\begin{equation}\label{E:orbit-freeness0}
		[x] = [\alpha^l(x)]
		\implies l = 0
		\qquad\text{for all } x\in \go,\ l\in\ZZ.
	\end{equation}
\end{enumerate}
Then $\htf$ is principal.
\end{prop}
\begin{proof} Let $\gamma = (h,g) \in \htf$
	satisfy $s(\gamma) = r(\gamma)$. Then $s(h) = r(h)$ and $\alpha^{c(h)}(s(g)) = r(g)$,
	so
	\[
	[s(g)] = [r(g)] = [\alpha^{c(h)}(s(g))].
	\]
	By~\eqref{E:orbit-freeness0}, $c(h) = 0$, and hence $r(g) = s(g)$. Since $h \in \operatorname{Iso}(H)$ with
	$c(h) = 0$ we have $h \in H^{(0)}$ by \eqref{eq:cycf}. Using principality of $G$, $r(g) = s(g)$ implies $g \in \go$.
	Thus $\gamma \in H^{(0)} \times \go = (\htf)^{(0)}$, and so $\htf$ is principal.
\end{proof}

In the following, we give some examples to show that groupoids satisfying \eqref{eq:cycf} are naturally-occuring.

\begin{ex}\label{E:cyc-D-T}
		Let $\mathcal{G}$ be the Deaconu-Renault groupoid. Then the natural cocycle
		\[
		c : \mathcal{G} \to \mathbb{Z}, \quad c(x,k,y)=k
		\]
satisfies \eqref{eq:cycf}.
\end{ex}
\begin{ex}
	Let $(G,E)$ be a self-similar action of a discrete group $G$ on a row-finite directed graph $E$ without source \cite{EP17, LY21}, and let $\mathcal{G}_{G,E}$ be the associated groupoid \cite{EP17} with canonical cocycle
	\[
	c([\alpha,g,\beta;\beta x]) = |\alpha| - |\beta|.
	\]
    $c$ satisfies \eqref{eq:cycf}.
\end{ex}
\begin{ex}
Let $X$ be a metrizable space that admits a free homeomorphism $\alpha : X\to X$. Then \eqref{E:orbit-freeness0} holds when $X$ is regarded as a groupoid $\{(x,x): x\in X\}$.
\end{ex}
\cite[Lemmas 6.3 and 7.3]{BCSA16} and Theorem~\ref{T:aut-existence} give further examples of principal groupoid $G$ and automorphism $\alpha$ satisfying \eqref{E:orbit-freeness0}. Next, we show that the $^*$-automorphism of $C_r^*(G)$ induces by $\alpha$ is not an inner automorphism.
\begin{lem}\label{L:freeness-outer}
Let $G$ be a topologically principal second countable \' etale groupoid with compact unit space, and $\alpha$ be a groupoid automorphism satisfying \eqref{E:orbit-freeness0}. Then the induced $^*$-automorphism $\alpha$ of $C_r^*(G)$ is aperiodic.
\end{lem}
\begin{proof}
    By \cite[Proposition 5.7]{Matui12}, it suffices to show that $\alpha^n$ is not in the topological full group $[[G]]$ of $G$ for all $n\ne 0$. Suppose, by contradiction, that $\alpha^n \in [[G]]$ for some $n\ne 0$. Fix $x\in G^{(0)}$. Since $[[G]]$ is a subgroup of the full group $[G]$, there exists $g\in G$ such that $r(g)=x$ and $s(g)=\alpha^n(x)$. In particular, $[x] = [\alpha^n (x)]$. This is impossible by \eqref{E:orbit-freeness0}. Hence, $\alpha \notin [[G]]$ for all $n\ne 0$ and the result follows.
\end{proof}

Recall that an ample groupoid $L$ is \emph{locally contracting} \cite{Delaroche97, BCSA16} if for every non-empty open
 set $W\subseteq L^{(0)}$, there exists a compact open bisection $B$ such that
\[
    r(B) \subsetneq s(B) \subseteq W.
\]
\begin{lem}\label{lem:lc}
	Let $G$ and $H$ be locally compact, Hausdorff, ample, \'etale groupoids,
	$\alpha\colon G\to G$ an automorphism, and $c\colon H\to\ZZ$ a cocycle. Suppose that
	$\mathcal{B}$ is a basis for the topology on $\go$ consisting of compact open sets such that
	\begin{equation}\label{cond:lc}
		\text{for every $V\in \mathcal{B}$ there exists $n\ge 1$ such that $\alpha^{-n}(V)\subseteq V$}.
	\end{equation}
	Suppose further that
	\begin{equation}\label{cond:grp_cocycle}
		\begin{aligned}
			\text{for every} &\text{ non-empty open } W\subseteq H^{(0)} \text{ and every } n\ge 1,
			\text{ there exists a compact open}\\
			&\text{bisection } U\subseteq H \text{ and } k\ge 0 \text{ such that }
			r(U)\subsetneq s(U)\subseteq W \text{ and } c(U)=\{nk\}.
		\end{aligned}
	\end{equation}
	Then $\htf$ is locally contracting.
\end{lem}
\begin{proof}
	Let $\mathcal{W}$ be a non-empty open set in $(\htf)^{(0)} = H^{(0)}\times\go$. Choose
	non-empty clopen sets $V_H\subseteq H^{(0)}$ and $V_G\in \mathcal{B}$ with $V_H\times
	V_G\subseteq \mathcal{W}$.
	
	By~\eqref{cond:lc}, there exists $l\ge 1$ such that $\alpha^{-l}(V_G)\subseteq V_G$.
	Applying~\eqref{cond:grp_cocycle} to $V_H$ and $l$ yields a compact open
	bisection $U\subseteq H$ and $k\ge 1$ such that
	\[
	r(U)\subsetneq s(U)\subseteq V_H \quad\text{and}\quad c(U)=\{kl\}.
	\]
	Since $\alpha^{-l}(V_G)\subseteq V_G$, applying this $k$ times gives
	$\alpha^{-kl}(V_G)\subseteq V_G$.
	
	Let $B:= U\times\alpha^{-kl}(V_G)\subseteq\htf$. Then $B$ is a compact open bisection
	since $U$ is a compact open bisection of $H$ and $\alpha^{-kl}(V_G)$ is clopen in $\go$.
	We compute
	\[
	r(B) = r(U)\times\alpha^{-kl}(V_G)
	\]
	and
	\[
	s(B) = s(U)\times\alpha^{c(U)}(\alpha^{-kl}(V_G)) = s(U)\times\alpha^{kl}(\alpha^{-kl}(V_G)) = s(U)\times V_G.
	\]
	Since $r(U)\subsetneq s(U)\subseteq V_H$ and $\alpha^{-kl}(V_G)\subseteq V_G$, we have
	\[
	r(B) = r(U)\times\alpha^{-kl}(V_G)
	\subsetneq s(U)\times V_G
	= s(B)
	\subseteq V_H\times V_G
	\subseteq \mathcal{W}.
	\]
	Hence $\htf$ is locally contracting.
\end{proof}
\section{Realization of Kirchberg algebras as principal groupoid \texorpdfstring{$C^*$-algebras}{}}\label{sec:kirch}

This section starts with a theorem which strengthens Theorem 2.1 of \cite{ES26} by deriving additional conclusions when $X$ admits a minimal homeomorphism. The theorem also provides a substantial example of a principal groupoid $G$ and an automorphism $\alpha\colon G\to G$ for which \eqref{E:orbit-freeness0} holds.

\begin{thm}[{c.f. \cite[Theorem 2.1]{ES26}}]\label{T:aut-existence}
Let $X$ be a second-countable, locally compact, Hausdorff space admitting a minimal homeomorphism. Then there exist a principal, minimal, second-countable, locally compact, Hausdorff, étale groupoid $G$ and a groupoid automorphism $\alpha\colon G\to G$ such that:
\begin{enumerate}
\item[(i)] $C^*(G)$ is a Kirchberg algebra satisfying
\begin{equation}\label{E:K_equiv}
K_0(C^*(G)) \cong K_0(C_0(X)), \qquad
K_1(C^*(G)) \cong K_1(C_0(X)).
\end{equation}
\item[(ii)] $\alpha$ induces a free action of $\ZZ$ on the orbit space of $G$, in the sense that
\begin{equation}\label{E:orbit_freeness}
    [z]=[\alpha^l(z)] \implies l=0
    \qquad\text{for all }z\in G^{(0)},\ l\in\mathbb Z.
\end{equation}
\end{enumerate}

If $X$ has finite covering dimension, then $G^{(0)}$ has finite covering dimension. If $X$ is compact, then $C^*(G)$ is unital, and the isomorphism
$K_0(C_0(X))\cong K_0(C^*(G))$ can be chosen to map $[1_{C(X)}]$ to $[1_{C^*(G)}]$ 
\end{thm}
\begin{proof}
The first part of the proof follows the argument in \cite[Theorem 2.1]{ES26}. While the proof of \cite[Theorem 2.1]{ES26} uses an arbitrary sequence $(v_n)_{n=1}^\infty$ such that every non-empty open subset of $X$ contains infinitely many terms of the sequence, we choose $(v_n)_{n=1}^\infty$ to satisfy this condition together with additional requirements needed for the subsequent argument.

Fix a minimal homeomorphism $h: X\to X$, $x_0 \in X$, and a bijection $f: \NN \to \ZZ$. Note that $\{h^k(x_0) : k\in \ZZ \}$ is dense in $X$ by the minimality of $h$. Define $v_n = h^{f(n)}(x_0)$. Then $\{v_n : n\in \NN\}$ is dense in $X$ and every non-empty open subset of $X$ contains infinitely many elements of $(v_n)_{n=1}^\infty$. We summarize the construction of $G$ as done in \cite[Theorem 2.1]{ES26}.

(i) Let $Z$ be the infinite compact metric space with $2\leq \dim(Z)\leq 3$, and $\rho\colon Z\to Z$ be the minimal homeomorphism obtained from \cite[Theorem 2.5]{DPS23}. Consider the topological graph $E= (E^0, E^1,r,s)$ with vertex set $E^0 = Z \times X$, edge set $E^1 = Z \times X \times \NN$, and domain and range maps given by $s(z,x,m) = (z,x)$ and $r(z,x,m) = (\rho(z),v_m)$ for all $(z,x,m) \in E^1$. Then $\partial E = E^\infty \sqcup E^*$, where
   \[
E^\infty
=
\left\{
\left((\rho^{-i}(z),v_{n_{i+1}},n_i)\right)_{i=1}^\infty
:\ z\in Z,\ (n_i)_{i=1}^\infty\in\mathbb{N}^{\mathbb{N}}
\right\}
\]
and for $k\ge 2$, we have
\[
\begin{aligned}
E^k =
\Bigl\{
&\bigl(
(\rho^{-1}(z),v_{n_2},n_1),\ldots,
(\rho^{-(k-1)}(z),v_{n_k},n_{k-1}),\\
&\qquad
(\rho^{-k}(z),x,n_k)
\bigr):
z\in Z,\ (n_i)_{i=1}^k\in\mathbb N^k,\ x\in X
\Bigr\}.
\end{aligned}
\]
The one-sided shift map
$\sigma\colon \partial E\setminus (Z\times X)\to\partial E$ is a local homeomorphism
\cite[Proposition 3.5]{Schafhauser18} and defines the Renault--Deaconu groupoid 
\[
\begin{aligned}
\Gamma(\partial E,\sigma)
:=
\bigl\{
(\mu,k-l,\nu)\in\partial E\times\mathbb Z\times\partial E:
&\ \mu\in\operatorname{dom}(\sigma^k),\
\nu\in\operatorname{dom}(\sigma^l),\\
&\ \sigma^k(\mu)=\sigma^l(\nu)
\bigr\}.
\end{aligned}
\]
Let $G := \Gamma(\partial E,\sigma)$. By the proof of \cite[Theorem 2.1]{ES26}, $G$ is a principal, minimal, amenable, second-countable, locally compact, Hausdorff, étale groupoid. Moreover, the $C^*$-algebra $\mathcal O(E)$ is a Kircheberg algebra which is isomorphic to the groupoid $C^*$-algebra $C^*(G)$, 
\[
K_0(C_0(X)) \cong K_0(C^*(G)), \qquad K_0(C_0(X)) \cong K_0(C^*(G)),
\]
and
\[
\dim(\partial E) \le 2\dim(Z)+\dim(X)+1.
\]
If $X$ is compact, then $C^*(G)$ is unital, and the isomorphism
$K_0(C(X))\cong K_0(C^*(G))$ can be chosen to map $[1_{C(X)}]$ to $[1_{C^*(G)}]$ as discussed in the proof of \cite[Theorem 2.1]{ES26}.

(ii) Define
\[
g\colon\mathbb Z\times\mathbb N\to\mathbb N,
\qquad
g(m,k)=f^{-1}(f(k)+m).
\]
Then
\[
g(0,k)=k,
\qquad \text{and}\qquad
g(m_1,g(m_2,k))=g(m_1+m_2,k).
\]
Set $\theta(n)=g(1,n)$. Then $\theta$ is a permutation of $\mathbb N$ conjugate to translation by $1$.

Notice that $h^m (v_k) = v_{g(m, k)}$. Now, define $H\colon\partial E\to\partial E$ by applying $h$ to the $X$-coordinate and $\theta$ to every index:
\[
H(z,x)=(z,h(x)),\qquad
H(z,x,n)=(z,h(x),\theta(n)),
\]
\[
H\left(
\left(\rho^{-i}(z),v_{n_{i+1}},n_i\right)_{i=1}^{\infty}
\right)
=
\left(
\left(\rho^{-i}(z),v_{\theta(n_{i+1})},\theta(n_i)\right)_{i=1}^{\infty}
\right),
\]
and, for $k\geq2$,
\[
\begin{aligned}
&H\left(
\left(\rho^{-i}(z),v_{n_{i+1}},n_i\right)_{i=1}^{k-1},
(\rho^{-k}(z),x,n_k)
\right)\\
&\qquad=
\left(
\left(\rho^{-i}(z),v_{\theta(n_{i+1})},\theta(n_i)\right)_{i=1}^{k-1},
(\rho^{-k}(z),h(x),\theta(n_k))
\right).
\end{aligned}
\]
Note that the topology on $\partial E$ is completely determined by \cite[Lemma 3.8]{KL17}. Combining the convergence of sequences described in Lemma \ref{L:topology} with the homeomorphism $h$ and the permutation $\theta$ of the discrete space $\mathbb N$, we obtain that $H$ is a homeomorphism. Its inverse is obtained by replacing $h$ and $\theta$ with $h^{-1}$ and $\theta^{-1}$, respectively.
Moreover,
\[
H(\sigma(\mu))=\sigma(H(\mu))
\qquad\text{for all }\mu\in \operatorname{dom}(\sigma).
\]
Thus $H$ induces the groupoid automorphism
\[
\alpha\colon G\to G,\qquad
\alpha(\mu,k-l,\nu)
=
(H(\mu),k-l,H(\nu)).
\]
Suppose that
\[
[(\mu,0,\mu)]
=
[\alpha^s(\mu,0,\mu)]
\]
for some $s\in\mathbb Z$ and $\mu\in\partial E$. Since
\[
\alpha^s(\mu,0,\mu)
=
(H^s(\mu),0,H^s(\mu)),
\]
there exist $m,n\in\mathbb N_{\ge 0}$ such that
\[
\sigma^m(\mu)=\sigma^n(H^s(\mu)).
\]

\emph{Case 1:} Let $\mu=(z,x)\in E^0$. Since $E^0$ is not contained in
$\operatorname{dom}(\sigma^m)$ for any $m\in \NN$, we must have $m=0$. Also,
$H^s(\mu)\in E^0$ implies $n=0$. Hence
\[
(z,x)=(z,h^s(x)),
\]
and therefore $h^s(x)=x$. Thus $s=0$.

\emph{Case 2:} Let $\mu\in E^k$ for some $k\geq1$. Since $H^s$ preserves
the length of finite paths, the equality
\[
\sigma^m(\mu)=\sigma^n(H^s(\mu))
\]
implies $m=n$. Write
\[
\mu=
\left(
(\rho^{-i}(z),v_{n_{i+1}},n_i)_{i=1}^{k-1},
(\rho^{-k}(z),x,n_k)
\right).
\]
If $m<k$, comparison of the terminal $X$-coordinates of
$\sigma^m(\mu)$ and $\sigma^m(H^s(\mu))$ gives
\[
x=h^s(x),
\]
and hence $s=0$. If $m=k$, then
\[
\sigma^k(\mu)= s(\mu)= (\rho^{-k}(z),x)
\quad\text{and}\quad
\sigma^k(H^s(\mu))=(\rho^{-k}(z),h^s(x)),
\]
so again $h^s(x)=x$ and $s=0$.

\emph{Case 3:} Let $\mu\in E^\infty$, say
\[
\mu=
\left(
(\rho^{-i}(z),v_{n_{i+1}},n_i)
\right)_{i=1}^\infty.
\]
Then
\[
\sigma^m(\mu)
=
\left(
(\rho^{-(m+i)}(z),v_{n_{m+i+1}},n_{m+i})
\right)_{i=1}^\infty,
\]
whereas
\[
\sigma^n(H^s(\mu))
=
\left(
(\rho^{-(n+i)}(z),
v_{\theta^s(n_{n+i+1})},
\theta^s(n_{n+i}))
\right)_{i=1}^\infty.
\]
Comparing the first $Z$-coordinates gives
\[
\rho^{-(m+1)}(z)=\rho^{-(n+1)}(z).
\]
Since $\rho$ is minimal, it has no periodic points, and hence $m=n$.
Comparing the $X$-coordinates of the first edge then gives
\[
v_{n_{m+2}}
=
v_{\theta^s(n_{m+2})}
=
v_{g(s,n_{m+2})}
=
h^s(v_{n_{m+2}}).
\]
Thus $h^s(v_{n_{m+2}})=v_{n_{m+2}}$, and so $s=0$.

Therefore,
\[
[(\mu,0,\mu)]=[\alpha^s(\mu,0,\mu)]
\quad\Longrightarrow\quad s=0
\]
for every $\mu\in\partial E$ and $s\in\mathbb Z$. Hence $\alpha$ satisfies \eqref{E:orbit_freeness}.
\end{proof}
\begin{thm}\label{thm:inv_tensor_ktheory}
Let $A$ be a separable $C^*$-algebra with automorphism
$\alpha \in \operatorname{Aut}(A)$, $B$ be a unital, separable,
nuclear $C^*$-algebra in the bootstrap class $\mathcal N$, and $\beta$ be a unital automorphism of $B$. Assume that
\[
K_0(B) \cong \mathbb Z, \qquad
K_1(B) = 0, \qquad
[1_B] \text{ generates } K_0(B).
\]
Then the equivariant $^*$-homomorphism
\[
\kappa \colon (A,\alpha) \longrightarrow
(A \otimes B,\alpha \otimes \beta),
\qquad
\kappa(a)=a\otimes 1_B,
\]
induces an isomorphism
\[
(\kappa \rtimes \mathbb Z)_* \colon
K_i(A \rtimes_\alpha \mathbb Z)
\xrightarrow{\ \cong\ }
K_i\bigl((A\otimes B)\rtimes_{\alpha\otimes\beta}\mathbb Z\bigr),
\qquad i=0,1.
\]
\end{thm}

\begin{proof}

Since $\kappa$ is $\mathbb Z$-equivariant, it induces a
$^*$-homomorphism
\[
\kappa\rtimes\mathbb Z \colon
A\rtimes_\alpha\mathbb Z
\longrightarrow
(A\otimes B)\rtimes_{\alpha\otimes\beta}\mathbb Z.
\]

By the Pimsner--Voiculescu six-term exact sequence (see \cite[Page 1565]{Barlak16} for example),
we obtain the commutative diagram

\hspace*{-1.1cm}
\begin{tikzcd}[
    column sep=1em,
    row sep=2.2em,
    cells={font=\small}
]
K_*(A)
\arrow[rr, "1-\alpha_*"]
\arrow[d, "\kappa_*"']
&&
K_*(A)
\arrow[r, "\iota_*"]
\arrow[d, "\kappa_*"']
&
K_*(A\rtimes_\alpha\mathbb Z)
\arrow[r, "\partial"]
\arrow[d, "(\kappa\rtimes\mathbb Z)_*"']
&
K_{*+1}(A)
\arrow[rr, "1-\alpha_*"]
\arrow[d, "\kappa_*"']
&&
K_{*+1}(A)
\arrow[d, "\kappa_*"]
\\
K_*(A\otimes B)
\arrow[rr, "1-(\alpha\otimes\beta)_*" {above, yshift=3pt}]
&&
K_*(A\otimes B)
\arrow[r, "\iota_*'"']
&
K_*((A\otimes B)\rtimes_{\alpha\otimes\beta}\mathbb Z)
\arrow[r, "\partial'"']
&
K_{*+1}(A\otimes B)
\arrow[rr, "1-(\alpha\otimes\beta)_*" {above, yshift=3pt}]
&&
K_{*+1}(A\otimes B)
\end{tikzcd}

Using the K\"unneth theorem \cite{Schochet81} and
\[
K_0(B)\cong\mathbb Z,
\qquad
K_1(B)=0,
\]
we obtain, for $i=0,1$, an isomorphism
\[
\psi_i\colon K_i(A)\otimes\mathbb Z
\xrightarrow{\ \cong\ }
K_i(A\otimes B).
\]
Since $[1_B]$ generates $K_0(B)\cong\mathbb Z$, the map
\[
\tau_i\colon K_i(A)\longrightarrow K_i(A)\otimes\mathbb Z,
\qquad
\tau_i(x)=x\otimes[1_B],
\]
is an isomorphism. Composing $\tau_i$ with $\psi_i$
gives an isomorphism
\[
\Phi_i \;=\; \psi_i\circ\tau_i\colon\ K_i(A)
\xrightarrow{\ \cong\ }
K_i(A\otimes B),
\qquad
\Phi_i(x)=x\times[1_B],
\]
where $\times$ denotes the external product in $K$-theory (see \cite[Section 6]{Willet21}, \cite{Schochet81})

By the definition of $\kappa$ and the external product, we get
\[
\kappa_*(x)=x\times[1_B],
\qquad x\in K_i(A).
\]
Thus $\kappa_*=\Phi_i$. Consequently the four vertical maps $\kappa_*$ are isomorphisms and the Five Lemma implies that
\[
(\kappa\rtimes\mathbb Z)_* \colon
K_0(A\rtimes_\alpha\mathbb Z)
\longrightarrow
K_0\bigl((A\otimes B)\rtimes_{\alpha\otimes\beta}\mathbb Z\bigr)
\]
and
\[
(\kappa\rtimes\mathbb Z)_* \colon
K_i(A \rtimes_\alpha \mathbb Z)
\xrightarrow{\ \cong\ }
K_i\bigl((A\otimes B)\rtimes_{\alpha\otimes\beta}\mathbb Z\bigr),
\qquad i=0,1.
\qedhere
\]
are isomorphisms.
\end{proof}
We are now ready to state the main result of this section.
\begin{thm}\label{T:main}
For every unital UCT Kirchberg algebra $A$, there exists an amenable, principal, minimal, second countable, locally compact Hausdorff, \'etale groupoid $M$ with finite-dimensional unit space $M^{(0)}$ such that $A \cong C^{*}(M)$. Consequently, every unital UCT Kirchberg algebra has a $C^*$-diagonal whose spectrum has a finite covering dimension.
\end{thm}
\begin{proof}
Let $A$ be a unital UCT Kirchberg algebra. By Lemma \ref{L:kat_dim}, there exists a Deaconu--Renault groupoid $H:= \Gamma(\partial E,\sigma)$ such that $A\cong C^{*}(H)$. Note that $H$ is  an amenable, topologically principal, second countable, locally compact Hausdorff, \'etale groupoid. Moreover, $H^{(0)} = \partial E$ has dimension at most $1$.

Let $Z$ be the infinite compact metric space with covering dimension at most 3 constructed in \cite[Theorem 2.5]{DPS23}. Taking $X=Z$ in Theorem \ref{T:aut-existence} and using the Kirchberg-Phillips classification result \cite{Kirchberg95, Phillips00}, we obtain
\begin{enumerate}
    \item[(i)] an amenable, principal, minimal, second countable, locally compact Hausdorff, \'etale groupoid $G$ with unit space $G^{(0)}$ of covering dimension at most 10, and
    \item[(ii)] a groupoid automorphism $\alpha\colon G\to G$  satisfying \eqref{E:orbit_freeness}
\end{enumerate}
such that $C^{*}(G) \cong \mathcal{O}_\infty$. 

Let $c: H \to \ZZ$ be the natural cocycle of the Deaconu-Renault groupoid $H$ defined by $c(x,n,y)= n$ and $\alpha$ be as in (ii) above. By Lemma \ref{lem:amenable} and Proposition \ref{prop:princ}, $M$ is an amenable, principal, second countable, locally compact Hausdorff, \'etale groupoid with finite-dimensional unit space $H^{(0)} \times G^{(0)}$. Moreover, the minimality of $M$ follows from Proposition \ref{prop:minimal} since $H$ and $G$ is minimal. Consequently, $C^*(M)$ is a unital, simple, nuclear $C^*$-algebra in the UCT class.

Let $\gamma$ be the action of $\mathbb{Z}$ on the skew-product groupoid $H(c)$ defined by
\[
    \gamma_n(r,m)=(r,m+n), \qquad x\in H, \qquad n,m\in\mathbb{N}.
\]
Let $\gamma$ also denote the induced action of $\mathbb{Z}$ on $C^*(H(c))$. Using Lemma \ref{T:crossed_rn}, we obtain a unital isomorphism
\begin{equation}\label{E:iso-H}
    C^*(H)
    \cong
    p\bigl(C^*(H(c))\rtimes_\gamma \mathbb{Z}\bigr)p,
\end{equation}
where $p$ is the full projection in
$C_c(\mathbb{Z},C^*(H(c)))$ given by
\[
    p(t)=
    \begin{cases}
        1_{H^{(0)}\times\{0\}}, & t=0,\\
        0, & t\neq 0.
    \end{cases}
\]
As a result, we have
\begin{equation}\label{E:k-theory-H}
    \bigl(
    K_0(C^*(H)),[1_{C^*(H)}],K_1(C^*(H))
    \bigr)
    \cong
    \bigl(
    K_0(C^*(H(c))\rtimes_\gamma\mathbb{Z}),[p],
    K_1(C^*(H(c))\rtimes_\gamma\mathbb{Z})
    \bigr).
\end{equation}
Using Theorem \ref{T:htf_crossed_rn}, we also obtain a unital isomorphism
\begin{equation}\label{E:iso-M}
    C^*(M)
    \cong
    q\left(
    \bigl(C^*(H(c))\otimes C^*(G)\bigr)
    \rtimes_{\gamma\otimes\alpha^{-1}}\mathbb{Z}
    \right)q,
\end{equation}
where $q\in C_c\left(\mathbb{Z},C^*(H(c))\otimes C^*(G)\right)$ is given by
\[
    q(t)=
    \begin{cases}
        1_{H^{(0)}\times\{0\}}\otimes 1_{G^{(0)}}, & t=0,\\
        0, & t\neq 0.
    \end{cases}
\]

Note that the equivariant $^*$-homomorphism
\[
\kappa\colon
(C^*(H(c)),\gamma)
\longrightarrow
(C^*(H(c))\otimes C^*(G),\gamma\otimes\alpha^{-1}),
\qquad
\kappa(a)=a\otimes 1_{C^*(G)},
\]
induces a $^*$-homomorphism
\begin{equation}\label{E:induced_hom}
\kappa\rtimes\mathbb{Z}\colon
C^*(H(c))\rtimes_\gamma\mathbb{Z}
\longrightarrow
\bigl(C^*(H(c))\otimes C^*(G)\bigr)
\rtimes_{\gamma\otimes\alpha^{-1}}\mathbb{Z}
\end{equation}
that maps $p$ to $q$. By Theorem \ref{thm:inv_tensor_ktheory}, we have an isomorphism on the $K$-theory groups
\begin{equation}\label{E:k_theory-M}
   (\kappa\rtimes\mathbb{Z})_*\colon
K_i(C^*(H(c))\rtimes_\gamma\mathbb{Z})
\xrightarrow{\ \cong\ }
K_i\bigl(
\bigl(C^*(H(c))\otimes C^*(G)\bigr)
\rtimes_{\gamma\otimes\alpha^{-1}}\mathbb{Z}
\bigr),
\qquad i=0,1.
\end{equation}

Combining \eqref{E:k-theory-H}, \eqref{E:iso-M}, \eqref{E:induced_hom}, and \eqref{E:k_theory-M}, we obtain
\begin{equation}\label{E:k_theory_iso}
    \bigl(
    K_0(C^*(H)),[1_{C^*(H)}],K_1(C^*(H))
    \bigr)
    \cong
    \bigl(
    K_0(C^*(M)),[1_{C^*(M)}],K_1(C^*(M))
    \bigr).
\end{equation}

Next, we show that $C^*(M)$ is purely infinite. By Lemma \ref{L:freeness-outer}, $\alpha^{-1}$ is an aperiodic $^*$-automorphism of $C^*(G)$. Since $C^*(G)\cong \mathcal{O}_\infty$ is a unital UCT kirchberg algebra, $\alpha^{-1}$ has the rokhlin property by \cite[Theorem 1]{Nakamura00}.

Using \cite[Theorem 3.2]{SP26}, we get that $\gamma \otimes \alpha^{-1}$ has finite rokhlin dimension. It follows from \cite[Theorem A]{BGSW22} that $C^*(H(c)) \otimes C^*(G)$  has nuclear dimension 1 since it is a separable, nuclear, $\mathcal{O}_\infty$-stable $C^*$-algebra. Combining \cite[Corollary 3.3]{SW19} with \cite[Theorem 5.2]{SW19}, we get that $\bigl(C^*(H(c))\otimes C^*(G)\bigr)
\rtimes_{\gamma\otimes\alpha^{-1}}\mathbb{Z}$ has finite nuclear dimension.

Furthermore, $C^*(H(c))\rtimes_{\gamma}\mathbb{Z}$ is a UCT Kirchberg algebra since $C^*(H)$ is a UCT Kirchberg algebra and
\[
C^*(H(c))\rtimes_{\gamma}\mathbb{Z}
\cong C^*(H)\otimes \mathcal{K}(\ell^2(\mathbb{Z})).
\]
Therefore, $\kappa\rtimes\mathbb{Z}$ is injective and the isomorphic copy of $C^*(H(c))\rtimes_{\gamma}\mathbb{Z}$ in
\(
\bigl(C^*(H(c))\otimes C^*(G)\bigr)
\rtimes_{\gamma\otimes\alpha^{-1}}\mathbb{Z}
\)
contains an infinite projection. It follows that 
\(
\bigl(C^*(H(c))\otimes C^*(G)\bigr)
\rtimes_{\gamma\otimes\alpha^{-1}}\mathbb{Z}
\)
is non-elementary. By \cite[Corollary 8.7]{Tikuisis14}, it must be $\mathcal{Z}$-stable. 

Since $C^*(M)$ is simple, \eqref{E:iso-M} implies that 
\(
\bigl(C^*(H(c))\otimes C^*(G)\bigr)
\rtimes_{\gamma\otimes\alpha^{-1}}\mathbb{Z}
\)
is a simple $\mathcal{Z}$-stable $C^*$-algebra containing an infinite projection. Hence, it is purely infinite by \cite[Corollary 6.8]{FLL22}. Using \eqref{E:iso-M} again, we conclude that $C^*(M)$ is purely infinite as well.

Finally, $C^*(M)$ is a unital UCT Kirchberg algebra. Thus, applying Kirchberg-Phillips classification result \cite{Kirchberg95, Phillips00} to \eqref{E:k_theory_iso}, we obtain $C^*(M) \cong C^*(H) \cong A$.
\end{proof}
\begin{cor}\label{C:main} Every UCT Kirchberg algebra \(A\) has a \(C^*\)-diagonal whose spectrum has finite covering dimension.
\end{cor}
\begin{proof} Let \(A\) be a UCT Kirchberg algebra. If \(A\) is unital, the result follows from Theorem \(\ref{T:main}\).

Suppose that \(A\) is non-unital. By Zhang's dichotomy \cite{Zhang92}, \(A\) is stable. There exists a unital UCT Kirchberg algebra \(B\) such that \(K_0(B)\cong K_0(A)\) and \(K_1(B)\cong K_1(A)\). By Theorem \(\ref{T:main}\), there exists an amenable, principal, minimal, second countable, locally compact Hausdorff étale groupoid \(M\), with finite-dimensional unit space, such that \(B\cong C^*(M)\).

Let \(\mathcal R=\mathbb Z\times\mathbb Z\) be the pair groupoid on \(\mathbb Z\), regarded as a discrete groupoid, so that \(C^*(\mathcal R)\cong\mathcal K(\ell_2(\mathbb Z))\) \cite[Theorem 3.1]{MW08}. Consider the product groupoid \(\mathcal G=M\times\mathcal R\). Then \(\mathcal G\) is amenable, principal, minimal, second countable, locally compact Hausdorff, and étale. Furthermore, \(C^*(\mathcal G)\cong C^*(M)\otimes\mathcal K(\ell_2(\mathbb Z))\cong B\otimes\mathcal K(\ell_2(\mathbb Z))\), and \(C^*(\mathcal G)\) is a stable UCT Kirchberg algebra.

Since \(A\) is also a stable UCT Kirchberg algebra and \(K_0(A)\cong K_0(C^*(\mathcal G))\) and \(K_1(A)\cong K_1(C^*(\mathcal G))\), the Kirchberg--Phillips classification theorem implies that \(A\cong C^*(\mathcal G)\).

Finally, since \(\mathcal G\) is principal and étale, \(C_0(\mathcal G^{(0)})\) is a \(C^*\)-diagonal in \(C^*(\mathcal G)\). Its spectrum \(\mathcal G^{(0)}=M^{(0)}\times\mathbb Z\) has the same covering dimension as \(M^{(0)}\), and hence has finite covering dimension. This completes the proof. 
\end{proof}
We note that the unit space of the \(C^*\)-diagonal constructed in Corollary \ref{C:main} for an arbitrary UCT Kirchberg algebra has covering dimension at most 11. This bound is not optimal, as demonstrated by the results in \cite{BCSA16, ES26b}, where the corresponding spectra are totally disconnected and hence have covering dimension zero.

Next, we highlight some special cases in which a UCT Kirchberg algebra admits a \(C^*\)-diagonal with lower-dimensional spectrum.

\begin{defn}
Let $X$ be a topological space and $\sigma\colon X\to X$ a continuous map. We say that $\sigma$ is \emph{strongly transitive} if, for every non-empty open set $U\subseteq X$, there exists $n\geq 0$ such that $\bigcup_{k=0}^{n}\sigma^k(U)=X$. We say that $\sigma$ is \emph{topologically mixing} if, for every pair of non-empty open sets $U,V\subseteq X$, there exists $N>0$ such that $\sigma^n(U)\cap V\neq\varnothing$ for all $n>N$. We say that $\sigma$ is \emph{topologically exact} if, for every non-empty open set $U\subseteq X$, there exists $n\geq 0$ such that $\sigma^n(U)=X$.
\end{defn}
\begin{thm}\label{T:D-T_diag}
  Let \(X\) and \(Y\) be compact metric spaces of finite covering dimension. Let \(\sigma \colon X \to X\) be a surjective local homeomorphism, and \(\alpha \colon Y \to Y\) be a minimal homeomorphism. Assume that \(\sigma\) is topologically exact, but not injective. Then \(C^*(\Gamma(X \times Y, \sigma \times \alpha))\) is a UCT Kirchberg algebra admitting a \(C^*\)-diagonal whose spectrum has covering dimension at most \(\dim(X)+\dim(Y)\).
\end{thm}
\begin{proof}
By Example \ref{E:D-T}, the Deaconu--Renault groupoid $\Gamma(X\times Y, \sigma \times \alpha)$ can be identified with a twisted product of $H:=\Gamma(X,\sigma)$ and $G:= {(x,x)\:x\in Y}$. Clearly, $G$ is principal, and $\alpha$ satisfies \eqref{E:orbit-freeness0}. Moreover, condition \eqref{eq:cycf} holds by Example \ref{E:cyc-D-T}. Hence, $\htf$ is a principal groupoid by Proposition \ref{prop:princ}.

To show that the groupoid $\htf$ is minimal, it suffices to show that condition B of Proposition \ref{prop:minimal} holds. The minimality of the homeomorphism $\alpha$ guarantees that condition B(ii) holds. To verify B(i), let $x\in X$ and let $U$ be any non-empty open subset of $X$. Since $\sigma$ is topologically exact, there exists $n\in \mathbb{N}$ such that $X= \sigma^n (U)$. By the surjectivity of $\sigma$, we have $X = \sigma^m (U)$ for all $m\ge n$. Consequently, for every $m\ge n$, there exists $y\in U$ such that $x= \sigma^m (y)$. Thus, $h=(x,-m, y) \in H$ satisfies $r(h)=x$ and $s(h)=y\in U$. Therefore, condition B(i) also holds, and $\htf$ is minimal.

By Proposition \ref{lem:amenable}, $\htf$ is amenable, since both the Deaconu--Renault groupoid $H$ and equivalence relation $G$ are amenable. Therefore, $C^*(\Gamma (X\times Y, \sigma \times \alpha)) \cong C^*(\htf)$ is a unital, simple, nuclear $C^*$-algebra \cite[Theorem 5.1]{BCFS14} with a $C^*$-diagonal whose spectrum is $X\times Y$. The covering dimension of $X\times Y$ is at most $\dim(X)+\dim(Y)$.

Finally, $C^*(\Gamma (X\times Y, \sigma \times \alpha))$ is purely infinite by \cite[Corollary 6.2]{CT12}, since $\sigma \times \alpha$ is not injective.
\end{proof}
\begin{rmk}
 Given a compact metric space $X$ and a surjective local homeomorphism $\sigma : X \to X$, recall that topological exactness of $\sigma$ is equivalent to simplicity of $C^*(c^{-1}(0))$, where $c$ is the natural cocycle of the associated Deaconu--Renault groupoid \cite[Proposition 4.1]{DS07}.
\end{rmk}
Let $E$ be a directed graph. Recall that $E$ is strongly connected if, for every pair of vertices $v,w\in E^0$, there exists a path $\alpha$ with $|\alpha|\geq 1$ such that $s(\alpha)=v$ and $r(\alpha)=w$. For each vertex $v\in E^0$, we define its period $d(v)$ to be the greatest common divisor of the lengths of all loops based at $v$. If there are no such loops, we set $d(v)=0$. Moreover, if $E$ is strongly connected, then all vertices have the same period (see \cite{PR03} for more details).
\begin{cor}\label{C:graph-Kirch}
    Let $E$ be a strongly connected finite directed graph with period 1. Then the graph C*-algebra $\mathcal{O}(E)$ is a unital UCT Kirchberg algebra admitting a \(C^*\)-diagonal whose spectrum has covering dimension at most 3.
\end{cor}
\begin{proof}
    Let $E^\infty =\{\alpha_1\alpha_2 \cdots : \alpha_i \in E^1 , s(\alpha_i)=r(\alpha_{i+1})\}$ be the infinite path space and $\sigma :E^\infty \to E^\infty$ defined by $\sigma(\alpha_1 \alpha_2 \cdots) = \alpha_2 \alpha_3 \cdots$ be the shift map. Then, there exists an isomorphism $\mathcal{O}(E) \cong C^*(\Gamma(E^\infty, \sigma))$ that maps the guage fixed point algebra $\mathcal{O}(E)^\tau$ to $C^*(c^{-1}(0))$ \cite[Proposition 2.2]{BCTW17}. By \cite[Theorem 6.2]{PR03}, $\mathcal{O}(E)^\tau$ is simple since $E$ is a strongly connected finite directed graph with period 1. Consequently, $\sigma$ is a surjective local homeomorphism which is topologically exact \cite[Proposition 4.1]{DS07} and not injective. 
    
    Let $Z$ be the infinite compact metric space with $2\leq \dim(Z)\leq 3$, and $\alpha \colon Z\to Z$ be the minimal homeomorphism obtained from \cite[Theorem 2.5]{DPS23}. Note that $E^\infty$ has covering dimension zero. Using Theorem \ref{T:D-T_diag}, $C^*(\Gamma (E^\infty \times Z,\sigma \times \alpha))$ is a unital UCT Kirchberg algebra. Using Kirchberg–Phillips Classification result and same argument as in \eqref{E:k_theory_iso}, the result follows. 
\end{proof}
The $p$-adic ring $C^*$-algebra has been studied extensively in \cite{ACR21, LL12, OY26}. It is the universal $C^*$-algebra generated by a unitary and an isometry satisfying certain relations. We show that it admits a $C^*$-diagonal with connected spectrum.
\begin{cor}\label{C:adic-diag}
    Let $p\ge 2$ be a natural number. Then the $p$-adic ring $C^*$-algebra $\mathcal{Q}_p$ is a unital UCT Kirchberg algebra admitting a $C^*$-diagonal with finite-dimensional connected spectrum.
\end{cor}
\begin{proof}
    Consider the local homeomorphism $\sigma\colon\mathbb{T}\to\mathbb{T}$ defined by $\sigma(x)=x^p$. By \cite{Deaconu95, OY26b}, we have $C^*(\Gamma(\mathbb{T},\sigma))\cong\mathcal{Q}_p$. Moreover, $\sigma$ is topologically exact since $C^*(c^{-1}(0))$ is simple by \cite[Example 3]{Deaconu95}, where $c$ is the natural cocycle of Deaconu--Renault groupoid.

    Let $Z$ be the infinite, compact, connected metric space and $\alpha\colon Z\to Z$ the minimal homeomorphism constructed in \cite[Theorem 2.5]{DPS23}. Note that $2\leq\dim(Z)\leq 3$. By Theorem \ref{T:D-T_diag}, $C^*(\Gamma(\mathbb{T}\times Z,\sigma\times\alpha))$ is a unital UCT Kirchberg algebra admitting a $C^*$-diagonal with finite-dimensional connected spectrum. The result now follows from the Kirchberg--Phillips classification theorem and the same argument as in \eqref{E:k_theory_iso}.
\end{proof}
\bibliographystyle{plain}
\bibliography{mybib}

\begin{thebibliography}{10}

\bibitem{ACR21}
Valeriano Aiello, Roberto Conti, and Stefano Rossi.
\newblock A hitchhiker's guide to endomorphisms and automorphisms of {C}untz algebras.
\newblock {\em Rend. Mat. Appl. (7)}, 42(2):61--162, 2021.

\bibitem{DR20}
C.~Anantharaman-Delaroche and J.~Renault.
\newblock {\em Amenable groupoids}, volume~36 of {\em Monographies de L'Enseignement Math\'ematique [Monographs of L'Enseignement Math\'ematique]}.
\newblock L'Enseignement Math\'ematique, Geneva, 2000.
\newblock With a foreword by Georges Skandalis and Appendix B by E. Germain.

\bibitem{Delaroche97}
Claire Anantharaman-Delaroche.
\newblock Purely infinite {$C^*$}-algebras arising from dynamical systems.
\newblock {\em Bull. Soc. Math. France}, 125(2):199--225, 1997.

\bibitem{Barlak16}
Sel\c{c}uk Barlak.
\newblock {$K$}-theory for the crossed products by certain actions of {$\mathbb{Z}^2$}.
\newblock {\em J. Noncommut. Geom.}, 10(4):1559--1587, 2016.

\bibitem{BL17}
Sel\c{c}uk Barlak and Xin Li.
\newblock Cartan subalgebras and the {UCT} problem.
\newblock {\em Adv. Math.}, 316:748--769, 2017.

\bibitem{BGSW22}
Joan Bosa, James Gabe, Aidan Sims, and Stuart White.
\newblock The nuclear dimension of {$\mathcal O_\infty$}-stable {$C^\ast$}-algebras.
\newblock {\em Adv. Math.}, 401:Paper No. 108250, 51, 2022.

\bibitem{BCFS14}
Jonathan Brown, Lisa~Orloff Clark, Cynthia Farthing, and Aidan Sims.
\newblock Simplicity of algebras associated to \'etale groupoids.
\newblock {\em Semigroup Forum}, 88(2):433--452, 2014.

\bibitem{BCSA16}
Jonathan~H. Brown, Lisa~Orloff Clark, Adam Sierakowski, and Aidan Sims.
\newblock Purely infinite simple {$C^*$}-algebras that are principal groupoid {$C^*$}-algebras.
\newblock {\em J. Math. Anal. Appl.}, 439(1):213--234, 2016.

\bibitem{BCTW17}
Nathan Brownlowe, Toke~Meier Carlsen, and Michael~F. Whittaker.
\newblock Graph algebras and orbit equivalence.
\newblock {\em Ergodic Theory Dynam. Systems}, 37(2):389--417, 2017.

\bibitem{CT12}
Toke~Meier Carlsen and Klaus Thomsen.
\newblock The structure of the {$C^*$}-algebra of a locally injective surjection.
\newblock {\em Ergodic Theory Dynam. Systems}, 32(4):1226--1248, 2012.

\bibitem{Deaconu95}
Valentin Deaconu.
\newblock Groupoids associated with endomorphisms.
\newblock {\em Trans. Amer. Math. Soc.}, 347(5):1779--1786, 1995.

\bibitem{DS07}
Valentin Deaconu and Fred Shultz.
\newblock {$C^*$}-algebras associated with interval maps.
\newblock {\em Trans. Amer. Math. Soc.}, 359(4):1889--1924, 2007.

\bibitem{DPS23}
Robin~J. Deeley, Ian~F. Putnam, and Karen~R. Strung.
\newblock Minimal homeomorphisms and topological {$K$}-theory.
\newblock {\em Groups Geom. Dyn.}, 17(2):501--532, 2023.

\bibitem{Engelking77}
Ryszard Engelking.
\newblock {\em Dimension theory}, volume~19 of {\em North-Holland Mathematical Library}.
\newblock North-Holland Publishing Co., Amsterdam-Oxford-New York; PWN---Polish Scientific Publishers, Warsaw, 1978.
\newblock Translated from the Polish and revised by the author.

\bibitem{ES26b}
Samuel Evington and Philipp Sibbel.
\newblock {$C^*$}-diagonals with cantor spectrum in cuntz algebras.
\newblock {\em J. Funct. Anal.}, 290(12):Paper No. 111418, 25, 2026.

\bibitem{ES26a}
Samuel Evington and Philipp Sibbel.
\newblock Every classifiable simple {$C^\ast$}-algebra has a {$C^\ast$}-diagonal.
\newblock {\em arXiv preprint arXiv:2611.04648}, 2026.

\bibitem{ES26}
Samuel Evington and Philipp Sibbel.
\newblock Principal groupoid models for stable uct kirchberg algebras.
\newblock {\em arXiv preprint arXiv:2605.30147}, 2026.

\bibitem{EP17}
Ruy Exel and Enrique Pardo.
\newblock Self-similar graphs, a unified treatment of {K}atsura and {N}ekrashevych {$\rm C^*$}-algebras.
\newblock {\em Adv. Math.}, 306:1046--1129, 2017.

\bibitem{FLL22}
Xuanlong Fu, Kang Li, and Huaxin Lin.
\newblock Tracial approximate divisibility and stable rank one.
\newblock {\em J. Lond. Math. Soc. (2)}, 106(4):3008--3042, 2022.

\bibitem{NR26}
Nikolay~A Ivanov and Ali~I Raad.
\newblock Every classifiable stably finite {$ C^*$}-algebra has an untwisted \'etale groupoid model.
\newblock {\em arXiv preprint arXiv:2611.16079}, 2026.

\bibitem{KQR01}
S.~Kaliszewski, John Quigg, and Iain Raeburn.
\newblock Skew products and crossed products by coactions.
\newblock {\em J. Operator Theory}, 46(2):411--433, 2001.

\bibitem{Katsura08}
Takeshi Katsura.
\newblock A class of {$C^*$}-algebras generalizing both graph algebras and homeomorphism {$C^*$}-algebras. {IV}. {P}ure infiniteness.
\newblock {\em J. Funct. Anal.}, 254(5):1161--1187, 2008.

\bibitem{Katsura09}
Takeshi Katsura.
\newblock Cuntz-{K}rieger algebras and {$C^\ast$}-algebras of topological graphs.
\newblock {\em Acta Appl. Math.}, 108(3):617--624, 2009.

\bibitem{Kirchberg95}
Eberhard Kirchberg.
\newblock Exact {${\rm C}^*$}-algebras, tensor products, and the classification of purely infinite algebras.
\newblock In {\em Proceedings of the {I}nternational {C}ongress of {M}athematicians, {V}ol.\ 1, 2 ({Z}\"urich, 1994)}, pages 943--954. Birkh\"auser, Basel, 1995.

\bibitem{KL17}
Alex Kumjian and Hui Li.
\newblock Twisted topological graph algebras are twisted groupoid {$C^*$}-algebras.
\newblock {\em J. Operator Theory}, 78(1):201--225, 2017.

\bibitem{KP99}
Alex Kumjian and David Pask.
\newblock {$C^*$}-algebras of directed graphs and group actions.
\newblock {\em Ergodic Theory Dynam. Systems}, 19(6):1503--1519, 1999.

\bibitem{kum86}
Alexander Kumjian.
\newblock On {$C^\ast$}-diagonals.
\newblock {\em Canad. J. Math.}, 38(4):969--1008, 1986.

\bibitem{LL12}
Nadia~S. Larsen and Xin Li.
\newblock The 2-adic ring {$C^\ast$}-algebra of the integers and its representations.
\newblock {\em J. Funct. Anal.}, 262(4):1392--1426, 2012.

\bibitem{LY21}
Hui Li and Dilian Yang.
\newblock Self-similar {$k$}-graph {$C^*$}-algebras.
\newblock {\em Int. Math. Res. Not. IMRN}, (15):11270--11305, 2021.

\bibitem{Li+Raad23}
Xin Li and Ali~I. Raad.
\newblock Constructing {$\rm C^*$}-diagonals in {AH}-algebras.
\newblock {\em Trans. Amer. Math. Soc.}, 376(12):8857--8875, 2023.

\bibitem{Li+Renault19}
Xin Li and Jean Renault.
\newblock Cartan subalgebras in {${\rm C}^*$}-algebras. {E}xistence and uniqueness.
\newblock {\em Trans. Amer. Math. Soc.}, 372(3):1985--2010, 2019.

\bibitem{SP26}
Sureshkumar M and Prahlad Vaidyanathan.
\newblock Rokhlin dimension: permanence properties and ideal separation.
\newblock {\em Groups Geom. Dyn.}, 20(2):555--588, 2026.

\bibitem{Matui12}
Hiroki Matui.
\newblock Homology and topological full groups of \'etale groupoids on totally disconnected spaces.
\newblock {\em Proc. Lond. Math. Soc. (3)}, 104(1):27--56, 2012.

\bibitem{MW08}
Paul~S. Muhly and Dana~P. Williams.
\newblock {\em Renault's equivalence theorem for groupoid crossed products}, volume~3 of {\em New York Journal of Mathematics. NYJM Monographs}.
\newblock State University of New York, University at Albany, Albany, NY, 2008.

\bibitem{Nakamura00}
Hideki Nakamura.
\newblock Aperiodic automorphisms of nuclear purely infinite simple {$C^*$}-algebras.
\newblock {\em Ergodic Theory Dynam. Systems}, 20(6):1749--1765, 2000.

\bibitem{DO24}
Dolapo Oyetunbi.
\newblock {$C^* $}-diagonal of inductive limit of 1-dimensional nccw complexes.
\newblock {\em arXiv preprint arXiv:2505.04011}, 2024.

\bibitem{OY26b}
Dolapo Oyetunbi and Dilian Yang.
\newblock Endomorphisms of the 2-adic ring {$C^*$}-algebra and its weyl group.
\newblock {\em arXiv preprint arXiv:2607.26172}, 2026.

\bibitem{OY26}
Dolapo Oyetunbi and Dilian Yang.
\newblock Maximality and symmetry related to the 2-adic ring {$C^*$}-algebra.
\newblock {\em J. Funct. Anal.}, 290(8):Paper No. 111349, 34, 2026.

\bibitem{PR03}
David Pask and Seung-Jai Rho.
\newblock Some intrinsic properties of simple graph {$C^*$}-algebras.
\newblock In {\em Operator algebras and mathematical physics ({C}onstan\c ta, 2001)}, pages 325--340. Theta, Bucharest, 2003.

\bibitem{Phillips00}
N.~Christopher Phillips.
\newblock A classification theorem for nuclear purely infinite simple {$C^*$}-algebras.
\newblock {\em Doc. Math.}, 5:49--114, 2000.

\bibitem{Renault80}
Jean Renault.
\newblock {\em A groupoid approach to {$C\sp{\ast} $}-algebras}, volume 793 of {\em Lecture Notes in Mathematics}.
\newblock Springer, Berlin, 1980.

\bibitem{Renault00}
Jean Renault.
\newblock Cuntz-like algebras.
\newblock In {\em Operator theoretical methods ({T}imi\c soara, 1998)}, pages 371--386. Theta Found., Bucharest, 2000.

\bibitem{Ren08}
Jean Renault.
\newblock Cartan subalgebras in {$C^*$}-algebras.
\newblock {\em Irish Math. Soc. Bull.}, (61):29--63, 2008.

\bibitem{Schafhauser18}
Christopher Schafhauser.
\newblock Traces on topological-graph algebras.
\newblock {\em Ergodic Theory Dynam. Systems}, 38(5):1923--1953, 2018.

\bibitem{Schochet81}
Claude Schochet.
\newblock Topological methods for {$C\sp{\ast} $}-algebras. {I}. {S}pectral sequences.
\newblock {\em Pacific J. Math.}, 96(1):193--211, 1981.

\bibitem{SW25}
Philipp Sibbel and Wilhelm Winter.
\newblock A cantor spectrum diagonal in {$\mathcal{O}_2$}.
\newblock {\em Proc. Amer. Math. Soc. Ser. B}, 12:210--217, 2025.

\bibitem{SSW20}
Aidan Sims, G\'abor Szab\'o, and Dana Williams.
\newblock {\em Operator algebras and dynamics: groupoids, crossed products, and {R}okhlin dimension}.
\newblock Advanced Courses in Mathematics. CRM Barcelona. Birkh\"auser/Springer, Cham, [2020] \copyright 2020.
\newblock Lecture notes from the Advanced Course held at Centre de Recerca Matem\`atica (CRM) Barcelona, March 13--17, 2017.

\bibitem{spielberg14}
Jack Spielberg.
\newblock Groupoids and {$C^*$}-algebras for categories of paths.
\newblock {\em Trans. Amer. Math. Soc.}, 366(11):5771--5819, 2014.

\bibitem{SW19}
G\'abor Szab\'o, Jianchao Wu, and Joachim Zacharias.
\newblock Rokhlin dimension for actions of residually finite groups.
\newblock {\em Ergodic Theory Dynam. Systems}, 39(8):2248--2304, 2019.

\bibitem{Tikuisis14}
Aaron Tikuisis.
\newblock Nuclear dimension, {$\mathcal {Z}$}-stability, and algebraic simplicity for stably projectionless {$C^\ast$}-algebras.
\newblock {\em Math. Ann.}, 358(3-4):729--778, 2014.

\bibitem{Willet21}
Rufus Willett.
\newblock Approximate ideal structures and {$K$}-theory.
\newblock {\em New York J. Math.}, 27:1--52, 2021.

\bibitem{Yeend06}
Trent Yeend.
\newblock Topological higher-rank graphs and the {$C^*$}-algebras of topological 1-graphs.
\newblock In {\em Operator theory, operator algebras, and applications}, volume 414 of {\em Contemp. Math.}, pages 231--244. Amer. Math. Soc., Providence, RI, 2006.

\bibitem{Zhang92}
Shuang Zhang.
\newblock Certain {$C^\ast$}-algebras with real rank zero and their corona and multiplier algebras. {I}.
\newblock {\em Pacific J. Math.}, 155(1):169--197, 1992.

\end{thebibliography}
\end{document}